\documentclass[12pt,reqno]{amsart}
\usepackage[margin=1in]{geometry}
\usepackage{amsmath, amssymb, amsthm}
\usepackage{mathrsfs}
\usepackage{enumitem}
\usepackage{placeins}
\usepackage[T2A, T1]{fontenc}
\usepackage{txfonts}
\usepackage[colorlinks=true,linkcolor=red,citecolor=red,urlcolor=red,hypertexnames=false,backref=page,hyperindex]{hyperref}

\theoremstyle{plain}
\newtheorem{theorem}{Theorem}[section]
\newtheorem{lemma}[theorem]{Lemma}
\newtheorem{proposition}[theorem]{Proposition}
\newtheorem{proposition-definition}[theorem]{Proposition-Definition}
\newtheorem{corollary}[theorem]{Corollary}
\theoremstyle{definition}
\newtheorem{definition}[theorem]{Definition}
\newtheorem{example}[theorem]{Example}
\newtheorem{remark}[theorem]{Remark}
\numberwithin{equation}{section}

\newcommand{\dr}{\triangleright}
\newcommand{\dl}{\triangleleft}

\newcommand{\End}{\operatorname{End}}
\newcommand{\Hom}{\operatorname{Hom}}
\newcommand{\id}{\mathrm{id}}

\begin{document}

\title[Extending structures for L-dendriform algebras]{Extending structures for L-dendriform algebras}

\author{Yuanchang Lin}
\address{School of Mathematics, North University of China, Taiyuan 030051, China}
\email{linyuanchang@mail.nankai.edu.cn}

\author{Shuangjian Guo$^{\ast}$}
\address{School of Mathematics and Statistics, School of Big Data Statistics, Guizhou University of Finance and Economics, Guiyang 550025, China}
\email{shuangjianguo@126.com}

\thanks{$^\ast$Corresponding author.}

\begin{abstract}
    We study the factorization and extension problems for L-dendriform algebras.
    A matched pair of L-dendriform algebras consists of two L-dendriform algebras, eight actions satisfying the module identities, and ten mixed compatibility conditions; such a datum is exactly what makes the direct sum of the underlying vector spaces carry an L-dendriform structure, and every factorization through two complementary subalgebras arises in this way.
    Unified products realize all L-dendriform algebra structures that contain a prescribed L-dendriform subalgebra, and the equivalence classes of unified products provide a classification of the L-dendriform algebras extending that subalgebra.
    Deformation maps parametrize the complements of a fixed L-dendriform subalgebra, and the isomorphism classes of these complements are the deformation maps modulo an explicit equivalence relation.
    Crossed products describe all extensions with prescribed quotient and kernel, and the second cohomology space classifies abelian extensions with a fixed induced module structure.
    We also obtain a purely L-dendriform characterization of L-dendriform bialgebras in terms of matched pairs of L-dendriform algebras.
\end{abstract}


\maketitle

\tableofcontents

%%%%%%%%%%%%%%%%%%%%%%%%%%%%%%%%%%%%%%%%%%%%%%%%%%%%%%%%%%%%%%%%%%%%%%
%%%%%%%%%%%%%%%%%%%%         Introduction         %%%%%%%%%%%%%%%%%%%%
%%%%%%%%%%%%%%%%%%%%%%%%%%%%%%%%%%%%%%%%%%%%%%%%%%%%%%%%%%%%%%%%%%%%%%
\section{Introduction}

Dendriform algebras were introduced by Loday~\cite{Loday1,Loday2} in connection with algebraic $K$-theory and operads.
Their three defining identities split associativity between two binary operations $\succ$ and $\prec$, so that $x \ast y=x\succ y+x\prec y$ is associative.
Their connections with pre-Lie algebras, Rota--Baxter operators and quadri-algebras are developed in \cite{AguiarLoday,LHB,Ronco,Uchino,Vallette}.
L-dendriform algebras were introduced by Bai, Liu and Ni~\cite{BLN} as the Lie-theoretic counterpart of dendriform algebras.
They arise in the study of pseudo-Hessian structures, $\mathcal{O}$-operators of pre-Lie algebras and the $S$-equation.
Each L-dendriform algebra carries horizontal and vertical pre-Lie products.
The bialgebra theory for L-dendriform algebras was developed by Ni and Bai~\cite{NiBai}, special L-dendriform bialgebras were related to Rota-Baxter Lie bialgebras in~\cite{BGLM}, and the operadic, higher and Leibniz-type constructions are treated in \cite{3Ldend,LeibnizDend,Vallette}.

The extending structures problem of Agore and Militaru~\cite{Agore1,Agore2,Agore3} asks, given an algebra A and a vector space E containing A, for all algebra structures on E with respect to which A is a subalgebra, together with their classification up to prescribed isomorphisms.
Unified products describe these structures, while bicrossed products describe the case of two complementary subalgebras.
The program has been carried out for dendriform algebras~\cite{ZhangWang}, anti-dendriform algebras~\cite{SunZeng}, 3-Lie algebras~\cite{Zinbiel} and pre-Poisson algebras\cite{prePoisson}, and the relations among anti-dendriform, anti-pre-Lie and Novikov-type structures are studied in~\cite{GaoLiuBai,LiuBai}.
The present paper treats the L-dendriform case, in which two operations are present throughout.

Theorems~\ref{main} and \ref{factorization} show that for two L-dendriform algebras with prescribed linear actions, the direct sum of their underlying vector spaces carries an L-dendriform algebra structure (bicrossed product) if and only if these data form a matched pair of L-dendriform algebras, and that every factorization $E=A\oplus B$ through L-dendriform subalgebras arises in this way.
We also compute the horizontal and vertical pre-Lie products of a bicrossed product (Lemma~\ref{lem:prelie}) and characterize L-dendriform bialgebras by matched pairs of L-dendriform algebras (Theorem~\ref{thm:mpeqv}).

Unified products describe all algebra structures containing $A$ as a subalgebra (Theorem~\ref{thm:universal}).
Their equivalence classes, under isomorphisms fixing $A$ pointwise, are identified with $\mathrm{EXT}(E,A)$ and classified by extending structures modulo an explicit equivalence in Theorem~\ref{thm:ES}.

For a fixed inclusion $A\subseteq E$, every vector space complement is the graph of a unique linear map into $A$, and deformation maps characterize those graphs that are L-dendriform subalgebras (Theorem~\ref{thm:graph-complements}).
We compute the induced products, describe the transformation of extending structures via an arbitrary linear map (Proposition~\ref{prop:change-complement}), and describe the isomorphism classes of complements by an explicit equivalence relation (Theorem~\ref{thm:classifying-complements}).
Examples exhibiting zero, one and two isomorphism classes of complements are given.
In the semi-direct case, deformation maps are precisely $\mathcal{O}$-operators (Corollary~\ref{cor:O-complements}).
This extends the deformation-map method of~\cite{AgoreMilitaruCC,AgoreCC} to the two-operation setting.

We next introduce crossed systems and crossed products, and show that every extension with prescribed quotient and kernel arises from a crossed system (Theorem~\ref{thm:GE}).
When the kernel is abelian, its induced module does not depend on the section.
The second cohomology space $H^2(A, V)$ then classifies the abelian extensions with a fixed induced module up to equivalence (Theorem~\ref{thm:H2}).
An explicit computation yields a non-split extension (Example~\ref{ex:hdfdi}).

The paper is organized as follows. In Section~\ref{prelim}, we recall L-dendriform algebras and their modules. In
Section~\ref{matched}, we  introduce matched pairs and bicrossed products, and proves the factorization results.
 In Section~\ref{unified}, we  present the construction of unified products and the classification of extending structures.
 In Section~\ref{complements}, we treat the classification of complements with explicit examples.
 In Section~\ref{crossed}, we discuss crossed products and abelian extensions. Appendices~\ref{app} and~\ref{app:unified} contain the component computations for matched pairs and unified products.

Throughout this paper, all vector spaces are finite-dimensional over a field $\mathbf{k}$ of characteristic zero.
The natural pairing between $V^*$ and $V$ is denoted by $\langle\cdot,\cdot\rangle$, and we write $[f,g]:=fg-gf$ for endomorphisms $f$ and $g$.

%%%%%%%%%%%%%%%%%%%%%%%%%%%%%%%%%%%%%%%%%%%%%%%%%%%%%%%%%%%%%%%%%%%%%%
%%%%%%%%%%%%%%%%%%%%    L-dendriform algebras     %%%%%%%%%%%%%%%%%%%%
%%%%%%%%%%%%%%%%%%%%%%%%%%%%%%%%%%%%%%%%%%%%%%%%%%%%%%%%%%%%%%%%%%%%%%
\section{L-dendriform algebras and their modules}\label{prelim}

We recall L-dendriform algebras and their module conventions that will be used in the sequel.

\begin{definition}[\cite{BLN}]\label{def:ldend}
    An \textbf{L-dendriform algebra} is a vector space $A$ equipped with two binary operations $\dr, \dl: A \otimes A \to A$ satisfying the following identities:
    \begin{align}
        x \dr (y \dr z) &= (x \dr y) \dr z + (x \dl y) \dr z + y \dr (x \dr z) - (y \dl x) \dr z - (y \dr x) \dr z, \label{L1}\\
        x \dr (y \dl z) &= (x \dr y) \dl z + y \dl (x \dr z) + y \dl (x \dl z) - (y \dl x) \dl z, \label{L2}
    \end{align}
    for all $x,y,z\in A$.
    We denote it by $(A, \dr, \dl)$, or simply by $A$ when no confusion can arise.
\end{definition}

The following result demonstrates the relationship between L-dendriform algebras and pre-Lie algebras.
Recall from~\cite{Burde} that a \textbf{pre-Lie algebra} is a vector space $A$ equipped with a binary operation $\circ: A \otimes A \to A$ such that
\begin{equation*}
	(x \circ y) \circ z - x \circ (y \circ z) = (y \circ x) \circ z - y \circ (x \circ z), \qquad \forall x, y, z \in A.
\end{equation*}

\begin{proposition}[\cite{BLN}]\label{prop:twoprelie}
    Let $(A, \dr, \dl)$ be an L-dendriform algebra.
    For all $x, y \in A$, define binary operations $\bullet, \circ: A \otimes A \to A$ by
    \begin{equation}\label{bullet-circ}
    	x \bullet y = x \dr y + x \dl y, \qquad
    	x \circ y = x \dr y - y \dl x.
    \end{equation}
    Then $(A, \bullet)$ and $(A, \circ)$ are pre-Lie algebras,
    called the \textbf{horizontal pre-Lie algebra} and the \textbf{vertical pre-Lie algebra} of $(A, \dr, \dl)$, and denoted by $(A_h, \bullet)$ and $(A_v, \circ)$, respectively.
\end{proposition}

\begin{example}[\cite{BLN}]
	Every associative algebra $(A, \cdot)$ can be regarded as an L-dendriform algebra by setting $x \dr y = x \cdot y$ and $x \dl y=0$ for all $x, y \in A$.
\end{example}

\begin{example}\label{ex:2dim}
	Let $A$ be the two-dimensional vector space with basis $\{e_1, e_2\}$, and define
	\begin{equation*}
		e_2\dr e_2=e_2,\qquad e_1\dl e_2=e_1,
	\end{equation*}
	with all other products being zero.
	Then $(A, \dr, \dl)$ is an L-dendriform algebra.
\end{example}

\begin{definition}[\cite{BLN}]\label{def:module}
    Let $(A, \dr, \dl)$ be an L-dendriform algebra.
    A \textbf{module} of $(A, \dr, \dl)$ is a quintuple $(V; l_\dr, r_\dr, l_\dl, r_\dl)$ consisting of a vector space $V$ and linear maps $l_\dr, r_\dr, l_\dl, r_\dl: A \to \End(V)$ satisfying
    \begin{align}
        [l_\dr(x), l_\dr(y)] &= l_\dr(x \dr y + x \dl y - y \dr x - y \dl x),\tag{M1}\label{M1}\\
        [l_\dr(x), l_\dl(y)] &= l_\dl(x \dr y - y \dl x) + l_\dl(y)l_\dl(x),\tag{M2}\label{M2}\\
        r_\dr(x\dr y) &= r_\dr(y)r_\dr(x) + r_\dr(y)r_\dl(x) + [l_\dr(x), r_\dr(y)] - r_\dr(y)l_\dl(x),\tag{M3}\label{M3}\\
        r_\dr(x\dl y) &= r_\dl(y)r_\dr(x)+l_\dl(x)r_\dr(y)+[l_\dl(x),r_\dl(y)],\tag{M4}\label{M4}\\
        [l_\dr(x),r_\dl(y)] &= r_\dl(x \dr y + x \dl y)-r_\dl(y)r_\dl(x),\tag{M5}\label{M5}
    \end{align}
    for all $x, y \in A$.
\end{definition}

As recalled in~\cite{BLN}, the five equations above are equivalent to the condition that the vector space $A \oplus V$ equipped with the following binary operations
\begin{equation*}
    (x,\; u) \dr(y,\; v) = (x \dr y,\; l_\dr(x)v + r_\dr(y)u),\quad
    (x,\; u) \dl (y,\; v) = (x \dl y,\; l_\dl(x)v + r_\dl(y)u), \quad
    \forall x, y \in A, u, v \in V,
\end{equation*}
is an L-dendriform algebra.
The resulting L-dendriform algebra is denoted by $A \ltimes_{l_\dr,r_\dr,l_\dl,r_\dl} V$ and called the \textbf{semi-direct product of $(A, \dr, \dl)$ by $(V; l_\dr,r_\dr,l_\dl,r_\dl)$}.

For every linear map $\rho: A \to \End(V)$, we adopt the negative-transpose convention
\begin{equation}\label{eq:negative-dual}
    \langle\rho^*(x)\xi,v\rangle=-\langle\xi,\rho(x)v\rangle,
    \qquad \forall x\in A,\ \xi\in V^*,\ v\in V.
\end{equation}

\begin{proposition}[\cite{BLN}]\label{prop:dual}
    Let $(A, \dr, \dl)$ be an L-dendriform algebra and $(V; l_\dr, r_\dr, l_\dl, r_\dl)$ a module of $(A, \dr, \dl)$.
    Then
    \begin{equation*}
    	\bigl(V^*;\; l_\dr^*+l_\dl^*-r_\dr^*-r_\dl^*,\; r_\dr^*,\; r_\dr^*-l_\dl^*,\; -r_\dr^*-r_\dl^*\bigr)
    \end{equation*}
    is a module of $(A, \dr, \dl)$.
\end{proposition}

\begin{example}[\cite{BLN}]\label{ex:regular}
	Let $(A, \dr, \dl)$ be an L-dendriform algebra.
	Define linear maps $L_\dr,R_\dr,L_\dl,R_\dl:A\to\End(A)$ by
	\begin{equation*}
		L_\dr(x)y=x\dr y,\quad
		R_\dr(y)x=x\dr y,\quad
		L_\dl(x)y=x\dl y,\quad
		R_\dl(y)x=x\dl y,\quad
		\forall x, y \in A.
	\end{equation*}
	Then $(A; L_\dr,R_\dr,L_\dl,R_\dl)$ and $(A^*; L_\dr^*+L_\dl^*-R_\dr^*-R_\dl^*, R_\dr^*, R_\dr^*-L_\dl^*, -R_\dr^*-R_\dl^*)$ are modules of $(A, \dr, \dl)$, called the \textbf{regular module} and \textbf{coregular module}, respectively.
\end{example}

%%%%%%%%%%%%%%%%%%%%%%%%%%%%%%%%%%%%%%%%%%%%%%%%%%%%%%%%%%%%%%%%%%%%%%
%%%%%%%%%%%%%%%%%%%%         Matched pairs        %%%%%%%%%%%%%%%%%%%%
%%%%%%%%%%%%%%%%%%%%%%%%%%%%%%%%%%%%%%%%%%%%%%%%%%%%%%%%%%%%%%%%%%%%%%
\section{Matched pairs of L-dendriform algebras and bicrossed products}\label{matched}

This section is devoted to matched pairs of L-dendriform algebras and their associated bicrossed products.
It is shown that, for two L-dendriform algebras with prescribed linear actions, the direct sum of their underlying vector spaces carries an L-dendriform algebra structure if and only if these data form a matched pair of L-dendriform algebras.
Conversely, every L-dendriform algebra that factorizes through two L-dendriform subalgebras arises from a matched pair of L-dendriform algebras.
Finally, a characterization of an L-dendriform bialgebra in terms of a matched pair of L-dendriform algebras is established.

\begin{definition}\label{def:matched}
    A \textbf{matched pair of L-dendriform algebras} is a tuple
    \begin{equation*}
    	\bigl(A,B;\; l_\dr,r_\dr,l_\dl,r_\dl;\; \alpha_\dr,\beta_\dr,\alpha_\dl,\beta_\dl\bigr),
    \end{equation*}
    consisting of L-dendriform algebras $(A,\dr_A,\dl_A)$ and $(B,\dr_B,\dl_B)$ together with linear maps
    \begin{equation*}
    	l_\dr,r_\dr,l_\dl,r_\dl: A \to \End(B), \qquad
    	\alpha_\dr,\beta_\dr,\alpha_\dl,\beta_\dl: B \to \End(A),
    \end{equation*}
    such that:
    \begin{enumerate}[label=(\roman*)]
        \item
        $(B; l_\dr,r_\dr,l_\dl,r_\dl)$ is a module of $(A,\dr_A,\dl_A)$;

        \item $(A; \alpha_\dr,\beta_\dr,\alpha_\dl,\beta_\dl)$ is a module of $(B,\dr_B,\dl_B)$;

        \item the following ten compatibility conditions hold for all $x,y\in A$ and $u,v\in B$:
	    \begin{equation}\label{C1}
	        \begin{aligned}
	        	&x\dr_A\beta_\dr(u)y-y\dr_A\beta_\dr(u)x-\beta_\dr(u)(x\dl_A y)+\beta_\dr(u)(y\dl_A x)\\
	            &\qquad-\beta_\dr(u)(x\dr_A y)+\beta_\dr(u)(y\dr_A x)-\beta_\dr(l_\dr(x)u)y+\beta_\dr(l_\dr(y)u)x=0,
	        \end{aligned}
	        \tag{C1}
	    \end{equation}
	    \begin{equation}\label{C2}
	        \begin{aligned}
	            &(\alpha_\dl(u)x)\dr_A y+(\alpha_\dr(u)x)\dr_A y-(\beta_\dl(u)x)\dr_A y-(\beta_\dr(u)x)\dr_A y+x\dr_A(\alpha_\dr(u)y)-\alpha_\dr(u)(x\dr_A y)\\
	            &\qquad-\alpha_\dr(l_\dl(x)u)y-\alpha_\dr(l_\dr(x)u)y+\alpha_\dr(r_\dl(x)u)y+\alpha_\dr(r_\dr(x)u)y+\beta_\dr(r_\dr(y)u)x=0,
	        \end{aligned}
	        \tag{C2}
	    \end{equation}
	    \begin{equation}\label{C3}
	        \begin{aligned}
	            &-y\dl_A(\beta_\dl(u)x)-y\dl_A(\beta_\dr(u)x)+x\dr_A(\beta_\dl(u)y)+\beta_\dl(u)(y\dl_A x)-\beta_\dl(u)(x\dr_A y)\\
	            &\qquad-\beta_\dl(l_\dl(x)u)y-\beta_\dl(l_\dr(x)u)y +\beta_\dr(l_\dl(y)u)x=0,
	        \end{aligned}
	        \tag{C3}
	    \end{equation}
	    \begin{equation}\label{C4}
	        \begin{aligned}
	            &(\alpha_\dl(u)x)\dl_A y-(\beta_\dr(u)x)\dl_A y+x\dr_A(\alpha_\dl(u)y)-\alpha_\dl(u)(x\dl_A y)-\alpha_\dl(u)(x\dr_A y)\\
	            &\qquad -\alpha_\dl(l_\dr(x)u)y+\alpha_\dl(r_\dl(x)u)y+\beta_\dr(r_\dl(y)u)x=0,
	        \end{aligned}
	        \tag{C4}
	    \end{equation}
	    \begin{equation}\tag{C5}\label{C5}
	    	\begin{aligned}
	    		&\alpha_\dr(u)(x\dl_A y)-(\alpha_\dr(u)x)\dl_A y+(\beta_\dl(u)x)\dl_A y
	    		-x\dl_A(\alpha_\dl(u)y)-x\dl_A(\alpha_\dr(u)y)\\
	    		&\qquad+\alpha_\dl(l_\dl(x)u)y-\alpha_\dl(r_\dr(x)u)y
	    		-\beta_\dl(r_\dl(y)u)x-\beta_\dl(r_\dr(y)u)x=0,
	    	\end{aligned}
	    \end{equation}
	    \begin{equation}\label{C6}
	        \begin{aligned}
	            &-u\dr_B(l_\dr(x)v)-(l_\dl(x)u)\dr_B v-(l_\dr(x)u)\dr_B v +(r_\dl(x)u)\dr_B v+(r_\dr(x)u)\dr_B v+l_\dr(x)(u\dr_B v)\\
	            &\qquad+l_\dr(\alpha_\dl(u)x)v+l_\dr(\alpha_\dr(u)x)v-l_\dr(\beta_\dl(u)x)v-l_\dr(\beta_\dr(u)x)v-r_\dr(\beta_\dr(v)x)u=0,
	        \end{aligned}
	        \tag{C6}
	    \end{equation}
	    \begin{equation}\label{C7}
	        \begin{aligned}
	            &u\dr_B(r_\dr(x)v)-v\dr_B(r_\dr(x)u)-r_\dr(\alpha_\dr(u)x)v+r_\dr(\alpha_\dr(v)x)u\\
	            &\qquad-r_\dr(x)(u\dl_B v)+r_\dr(x)(v\dl_B u)-r_\dr(x)(u\dr_B v)+r_\dr(x)(v\dr_B u)=0,
	        \end{aligned}
	        \tag{C7}
	    \end{equation}
	    \begin{equation}\label{C8}
	        \begin{aligned}
	            &-u\dl_B(l_\dl(x)v)-u\dl_B(l_\dr(x)v)-(l_\dr(x)u)\dl_B v+(r_\dl(x)u)\dl_B v+l_\dr(x)(u\dl_B v)\\
	            &\qquad+l_\dl(\alpha_\dl(u)x)v-l_\dl(\beta_\dr(u)x)v-r_\dl(\beta_\dl(v)x)u-r_\dl(\beta_\dr(v)x)u=0,
	        \end{aligned}
	        \tag{C8}
	    \end{equation}
	    \begin{equation}\label{C9}
	        \begin{aligned}
	            &-v\dl_B(r_\dl(x)u)-v\dl_B(r_\dr(x)u)+u\dr_B(r_\dl(x)v)+r_\dl(x)(v\dl_B u)-r_\dl(x)(u\dr_B v)\\
	            &\qquad-r_\dl(\alpha_\dl(u)x)v-r_\dl(\alpha_\dr(u)x)v+r_\dr(\alpha_\dl(v)x)u=0.
	        \end{aligned}
	        \tag{C9}
	    \end{equation}
	    \begin{equation}\tag{C10}\label{C10}
	        \begin{aligned}
	            &(l_\dl(x)u)\dl_B v-(r_\dr(x)u)\dl_B v+u\dr_B(l_\dl(x)v)-l_\dl(x)(u\dl_B v)-l_\dl(x)(u\dr_B v)\\
	            &\qquad-l_\dl(\alpha_\dr(u)x)v+l_\dl(\beta_\dl(u)x)v
	            +r_\dr(\beta_\dl(v)x)u=0.
	        \end{aligned}
	    \end{equation}
	\end{enumerate}
\end{definition}

\begin{remark}\label{rmk:linear}
    Let $(A,\dr_A,\dl_A)$ and $(B,\dr_B,\dl_B)$ be L-dendriform algebras, $l_\dr,r_\dr,l_\dl,r_\dl:A\to\End(B)$ be linear maps.
    Regard \eqref{C1}--\eqref{C10} as equations for the unknown maps $\alpha_\dr,\beta_\dr,\alpha_\dl,\beta_\dl$.
    Then
    \begin{enumerate}[label=(\roman*)]
        \item
        \eqref{C1}--\eqref{C5} are homogeneous linear in $\alpha_\dr,\beta_\dr,\alpha_\dl,\beta_\dl$;

        \item
        \eqref{C6}--\eqref{C10} are affine linear in these maps.
    \end{enumerate}
    Consequently, once the actions of $A$ on $B$ (i.e., $l_\dr,r_\dr,l_\dl,r_\dl$) are fixed,
    a matched pair of L-dendriform algebras extending these actions is obtained by first solving the affine linear system formed by (i) and (ii),
    and then imposing the module equations for $\alpha_\dr,\beta_\dr,\alpha_\dl,\beta_\dl$, which are quadratic.
\end{remark}

\begin{example}\label{ex:mpa}
    Let $A$ be the L-dendriform algebra with basis $\{e_1,e_2\}$ and nonzero products
    \begin{equation*}
    	e_2\dr e_2=e_2,\qquad e_1\dl e_2=e_1.
    \end{equation*}
    Take $B=A$, endowed with the regular actions of $A$.
    Define the actions of $B$ on $A$ by
    \begin{equation*}
    	\alpha_\dr(e_2)e_1=e_1,\qquad \beta_\dl(e_2)e_1=e_1,
    \end{equation*}
    with all other action values zero.
    Then $(A,A;\;L_\dr,R_\dr,L_\dl,R_\dl;\;\alpha_\dr,0,0,\beta_\dl)$ is a matched pair of L-dendriform algebras.
\end{example}

We now present the two main theorems of this section, which characterize matched pairs of L-dendriform algebras and establish that every factorization arises in this way.

\begin{theorem}\label{main}
    Let $(A,\dr_A,\dl_A)$ and $(B,\dr_B,\dl_B)$ be L-dendriform algebras, and let
    \begin{equation*}
    	l_\dr,r_\dr,l_\dl,r_\dl:A\to\End(B),\qquad
    	\alpha_\dr,\beta_\dr,\alpha_\dl,\beta_\dl:B\to\End(A)
    \end{equation*}
    be linear maps.
    For all $x, y \in A$ and $u, v \in B$, define two binary operations $\dr$ and $\dl$ on $A\oplus B$ by
    \begin{equation}\label{prod}
    	\begin{aligned}
    		(x,\;u)\dr(y,\;v)&=\bigl(x\dr_A y+\alpha_\dr(u)y+\beta_\dr(v)x,\;
    		u\dr_B v+l_\dr(x)v+r_\dr(y)u\bigr),\\
    		(x,\;u)\dl(y,\;v)&=\bigl(x\dl_A y+\alpha_\dl(u)y+\beta_\dl(v)x,\;
    		u\dl_B v+l_\dl(x)v+r_\dl(y)u\bigr).
    	\end{aligned}
    \end{equation}
    Then $(A \oplus B, \dr, \dl)$ is an L-dendriform algebra if and only if $\bigl(A,B;\;l_\dr,r_\dr,l_\dl,r_\dl;\;\alpha_\dr,\beta_\dr,\alpha_\dl,\beta_\dl\bigr)$ is a matched pair of L-dendriform algebras.
    In this case, $(A \oplus B, \dr, \dl)$ is called the \textbf{bicrossed product} of the matched pair and is denoted by
    \begin{equation*}
    	A \bowtie^{\alpha_\dr,\beta_\dr,\alpha_\dl,\beta_\dl}_{l_\dr,r_\dr,l_\dl,r_\dl} B.
    \end{equation*}
\end{theorem}

The proof is given in Appendix~\ref{app}.
It proceeds by expanding the two identities \eqref{L1} and \eqref{L2} for $A \oplus B$ on triples whose entries lie in $A$ or $B$.
By multilinearity, it suffices to verify these identities on such triples.

\begin{theorem}\label{factorization}
	Let $(E, \dr_E, \dl_E)$ be an L-dendriform algebra, and let $A$ and $B$ be L-dendriform subalgebras of $E$ such that $E=A \oplus B$ (as vector spaces).
	Then there exist linear maps
	\begin{equation*}
		l_\dr,r_\dr,l_\dl,r_\dl:A\to\End(B),\qquad
		\alpha_\dr,\beta_\dr,\alpha_\dl,\beta_\dl:B\to\End(A)
	\end{equation*}
	such that $(A,B;\;l_\dr,r_\dr,l_\dl,r_\dl;\;\alpha_\dr,\beta_\dr,\alpha_\dl,\beta_\dl)$ is a matched pair of L-dendriform algebras and the map
	\begin{equation*}
		\Phi: A \bowtie^{\alpha_\dr,\beta_\dr,\alpha_\dl,\beta_\dl}_{l_\dr,r_\dr,l_\dl,r_\dl} B \longrightarrow E,\qquad
		\Phi(x,\; u) = x + u,\qquad
		\forall x\in A,\ u\in B,
	\end{equation*}
	is an isomorphism of L-dendriform algebras.
\end{theorem}
\begin{proof}
	Let $p_A: E \to A$ and $p_B: E \to B$ be the canonical projections with kernels $B$ and $A$, respectively.
	For all $x \in A$ and $u \in B$, define linear maps
	\begin{equation*}
		l_\dr,r_\dr,l_\dl,r_\dl:A\to\End(B),\qquad
		\alpha_\dr,\beta_\dr,\alpha_\dl,\beta_\dl:B\to\End(A)
	\end{equation*}
	by
	\begin{align*}
		\beta_\dr(u)x&=p_A(x\dr_E u), & l_\dr(x)u&=p_B(x\dr_E u), &
		\alpha_\dr(u)x&=p_A(u\dr_E x), & r_\dr(x)u&=p_B(u\dr_E x),\\
		\beta_\dl(u)x&=p_A(x\dl_E u), & l_\dl(x)u&=p_B(x\dl_E u), &
		\alpha_\dl(u)x&=p_A(u\dl_E x), & r_\dl(x)u&=p_B(u\dl_E x).
	\end{align*}
	Define two binary operations $\dr$ and $\dl$ on $A\oplus B$ by \eqref{prod}.
	Then, for all $x, y \in A$ and $u, v \in B$,
	\begin{align*}
		\Phi((x,\; u) \dr (y,\; v)) &= x\dr_A y+\alpha_\dr(u)y+\beta_\dr(v)x +
		u\dr_B v+l_\dr(x)v+r_\dr(y)u \\
		&= x \dr_E y + p_A(u\dr_E y) + p_A(x\dr_E v) + u\dr_E v + p_B(x\dr_E v) + p_B(u\dr_E y) \\
		&=x \dr_E y + u\dr_E y + x\dr_E v + u\dr_E v = \Phi(x,\; u) \dr_E \Phi(y,\; v),
	\end{align*}
	and similarly $\Phi((x,\; u) \dl (y,\; v)) = \Phi(x,\; u) \dl_E \Phi(y,\; v)$.
	Since $\Phi$ is a linear isomorphism of vector spaces, $(A \oplus B, \dr, \dl)$ is an L-dendriform algebra isomorphic to $(E, \dr_E, \dl_E)$.
	Theorem~\ref{main} then implies that these data form a matched pair of L-dendriform algebras.
\end{proof}

\begin{corollary}\label{cor:factor}
	An L-dendriform algebra $E$ admits a factorization through two L-dendriform algebras $A$ and $B$, meaning that $A$ and $B$ are L-dendriform subalgebras of $E$ with $E = A \oplus B$ (as vector spaces), if and only if $E \cong A \bowtie^{\alpha_\dr,\beta_\dr,\alpha_\dl,\beta_\dl}_{l_\dr,r_\dr,l_\dl,r_\dl} B$ for some matched pair of L-dendriform algebras.
\end{corollary}
\begin{proof}
	It follows from Theorem \ref{main} and Theorem \ref{factorization}.
\end{proof}

\begin{example}
	A module $(V; l_\dr,r_\dr,l_\dl,r_\dl)$ of an L-dendriform algebra $(A, \dr, \dl)$ can be regarded as a matched pair of L-dendriform algebras with $V$ an abelian L-dendriform algebra and $\alpha_\dr=\beta_\dr=\alpha_\dl=\beta_\dl=0$.
	The resulting bicrossed product is exactly the semi-direct product of $(A, \dr, \dl)$ by $(V; l_\dr,r_\dr,l_\dl,r_\dl)$.
\end{example}

\begin{example}\label{subsec:matched}
    Let $(A,A;\;L_\dr,R_\dr,L_\dl,R_\dl;\;\alpha_\dr,0,0,\beta_\dl)$ be the matched pair of L-dendriform algebras given in Example~\ref{ex:mpa}.
    In $A\oplus A$, we identify $e_i$ with $(e_i,0)$ in the first copy and write $f_i=(0,e_i)$ for the same vector in the second copy, so that $e_1,e_2,f_1,f_2$ is a basis of $A\oplus A$.
    Therefore, by Theorem~\ref{main}, there exists an L-dendriform algebra $A \bowtie^{\alpha_\dr,\beta_\dr,\alpha_\dl,\beta_\dl}_{l_\dr,r_\dr,l_\dl,r_\dl} A$, whose products are as follows.

	\begin{table}[htbp]
		\centering
		\begin{minipage}{0.5\textwidth}
			\centering
			\caption{The $\dr$-products.}\label{tab:tri}
			\begin{tabular}{c|cccc}
				$\dr$ & $e_1$ & $e_2$ & $f_1$ & $f_2$\\\hline
				$e_1$ & $0$ & $0$ & $0$ & $0$\\
				$e_2$ & $0$ & $e_2$ & $0$ & $f_2$\\
				$f_1$ & $0$ & $0$ & $0$ & $0$\\
				$f_2$ & $e_1$ & $f_2$ & $0$ & $f_2$
			\end{tabular}
		\end{minipage}\hfill
		\begin{minipage}{0.5\textwidth}
			\centering
			\caption{The $\dl$-products.}\label{tab:pre}
			\begin{tabular}{c|cccc}
				$\dl$ & $e_1$ & $e_2$ & $f_1$ & $f_2$\\\hline
				$e_1$ & $0$ & $e_1$ & $0$ & $e_1+f_1$\\
				$e_2$ & $0$ & $0$ & $0$ & $0$\\
				$f_1$ & $0$ & $f_1$ & $0$ & $f_1$\\
				$f_2$ & $0$ & $0$ & $0$ & $0$
			\end{tabular}
		\end{minipage}
	\end{table}
    For instance, $e_2\dr f_2=(e_2,0)\dr(0,e_2)=(0,\,L_\dr(e_2)e_2)=(0,\,e_2\dr e_2)=(0, e_2)=f_2$.
    Neither of the two copies of $A$ is an ideal of $A \bowtie^{\alpha_\dr,\beta_\dr,\alpha_\dl,\beta_\dl}_{l_\dr,r_\dr,l_\dl,r_\dl} A$.
    In fact, $f_2\dr e_1=e_1$ does not belong to the second copy, while $e_1\dl f_2=e_1+f_1$ does not belong to the first copy.
    Therefore, relative to these two summands, the factorization is neither a direct product of L-dendriform algebras nor a semi-direct product.
\end{example}

We conclude this section by presenting a characterization of L-dendriform bialgebras introduced in \cite{NiBai} in terms of matched pairs of L-dendriform algebras.

\begin{proposition-definition}{\rm (\cite[Theorem~3.5]{Bai2}).}\label{prodef-mppl}
	Let $(A, \bullet_A)$ and $(B, \bullet_B)$ be pre-Lie algebras, and let
	\begin{equation*}
		l, r: A \to\End(B),\qquad
		\alpha, \beta: B \to \End(A),
	\end{equation*}
	be linear maps.
	Then $\bigl(A,B;\;l, r;\;\alpha,\beta\bigr)$ is a \textbf{matched pair of pre-Lie algebras} if and only if the vector space $A \oplus B$, equipped with the following binary operation
	\begin{equation*}
		(x,\; u) \bullet (y,\; v) = \bigl(x \bullet_A y + \alpha(u)y+\beta(v)x,\;
		u \bullet_B v+l(x)v+r(y)u\bigr),\qquad \forall x, y \in A, u, v \in B, \label{prodpl}
	\end{equation*}
	is a pre-Lie algebra.
	In this case, the resulting pre-Lie algebra $(A \oplus B, \bullet)$ is denoted by $A \bowtie^{\alpha,\beta}_{l, r} B$.
\end{proposition-definition}

\begin{lemma}\label{lem:prelie}
	Let $(A,B;\;l_\dr,r_\dr,l_\dl,r_\dl;\;\alpha_\dr,\beta_\dr,\alpha_\dl,\beta_\dl)$ be a matched pair of L-dendriform algebras, and $A \bowtie^{\alpha_\dr,\beta_\dr,\alpha_\dl,\beta_\dl}_{l_\dr,r_\dr,l_\dl,r_\dl} B$ the associated bicrossed product.
	As in \eqref{bullet-circ}, for all $x, y \in A$ and $u, v \in B$, write
	\begin{equation*}
		x\bullet_A y=x\dr_A y+x\dl_A y,\quad u\bullet_B v=u\dr_B v+u\dl_B v,\quad
		x\circ_A y=x\dr_A y-y\dl_A x,\quad
		u\circ_B v=u\dr_B v-v\dl_B u.
	\end{equation*}
	Then:
	\begin{enumerate}[label=(\roman*)]
		\item the horizontal pre-Lie algebra of $A \bowtie^{\alpha_\dr,\beta_\dr,\alpha_\dl,\beta_\dl}_{l_\dr,r_\dr,l_\dl,r_\dl} B$ is the vector space $A\oplus B$ with the operation
		\[
		(x,\; u)\bullet(y,\; v)=\bigl(x\bullet_A y+(\alpha_\dr+\alpha_\dl)(u)y+(\beta_\dr+\beta_\dl)(v)x,\;
		u\bullet_B v+(l_\dr+l_\dl)(x)v+(r_\dr+r_\dl)(y)u\bigr),
		\]
		and it contains $(A_h,\bullet_A)$ and $(B_h,\bullet_B)$ as pre-Lie subalgebras;
		\item the vertical pre-Lie algebra of $A \bowtie^{\alpha_\dr,\beta_\dr,\alpha_\dl,\beta_\dl}_{l_\dr,r_\dr,l_\dl,r_\dl} B$ is the vector space $A\oplus B$ with the operation
		\[
		(x,\; u)\circ(y,\; v)=\bigl(x\circ_A y+(\alpha_\dr-\beta_\dl)(u)y+(\beta_\dr-\alpha_\dl)(v)x,\;
		u\circ_B v+(l_\dr-r_\dl)(x)v+(r_\dr-l_\dl)(y)u\bigr),
		\]
		and it contains $(A_v,\circ_A)$ and $(B_v,\circ_B)$ as pre-Lie subalgebras.
	\end{enumerate}
	Consequently, $\bigl(A_h,B_h;l_\dr + l_\dl, r_\dr + r_\dl;\alpha_\dr + \alpha_\dl, \beta_\dr + \beta_\dl\bigr)$ and $\bigl(A_v,B_v; l_\dr - r_\dl, r_\dr - l_\dl; \alpha_\dr - \beta_\dl, \beta_\dr - \alpha_\dl\bigr)$ are matched pairs of pre-Lie algebras.
\end{lemma}
\begin{proof}
	The proof is straightforward.
\end{proof}

\begin{theorem}\label{thm:mpeqv}
	Let $(A, \dr_A, \dl_A)$ and $(A^*, \dr_{A^*}, \dl_{A^*})$ be L-dendriform algebras.
	Then
	\begin{equation*}
		\bigl(A_h, (A^*)_h;\; L_{\dr_{A}}^* - R_{\dl_A}^*,\; -R_{\dl_{A}}^*;\; L_{\dr_{A^*}}^* - R_{\dl_{A^*}}^*,\; -R_{\dl_{A^*}}^*\bigr)
	\end{equation*}
	is a matched pair of pre-Lie algebras if and only if
	\begin{equation*}
		(A, A^*; L_{\dr_{A}}^*\!+\!L_{\dl_{A}}^*\!-\!R_{\dr_{A}}^*\!-\!R_{\dl_{A}}^*,R_{\dr_{A}}^*,R_{\dr_{A}}^*\!-\!L_{\dl_{A}}^*, \!-R_{\dr_{A}}^*\!-\!R_{\dl_{A}}^*; L_{\dr_{A^*}}^*\!+\!L_{\dl_{A^*}}^*\!-\!R_{\dr_{A^*}}^*\!-\!R_{\dl_{A^*}}^*, R_{\dr_{A^*}}^*, R_{\dr_{A^*}}^*\!-\!L_{\dl_{A^*}}^*, \!-R_{\dr_{A^*}}^*\!-\!R_{\dl_{A^*}}^*)
	\end{equation*}
	is a matched pair of L-dendriform algebras.
\end{theorem}
\begin{proof}
	The ``if'' implication follows from Lemma~\ref{lem:prelie}.
	Conversely, suppose that $(A_h, (A^*)_h;L_{\dr_{A}}^* - R_{\dl_A}^*,-R_{\dl_{A}}^*; L_{\dr_{A^*}}^* - R_{\dl_{A^*}}^*,-R_{\dl_{A^*}}^*)$ is a matched pair of pre-Lie algebras.
	By~\cite[Theorem 2.6 and Proposition 3.3]{NiBai}, the pre-Lie algebra $(A_h \bowtie^{L_{\dr_{A^*}}^* - R_{\dl_{A^*}}^*,-R_{\dl_{A^*}}^*}_{L_{\dr_{A}}^* - R_{\dl_A}^*,-R_{\dl_{A}}^*} (A^*)_h, \bullet)$, together with the bilinear form $\mathfrak{B}_p$ defined by
	\begin{equation*}
		\mathfrak{B}_p((x,\; a^*),\; (y,\; b^*)) = a^*(y) + b^*(x), \quad \forall x, y \in A, a^*, b^* \in A^*,
	\end{equation*}
	carries an L-dendriform algebra structure $\dr, \dl$ on $A \oplus A^*$ determined by
	\begin{align*}
		\mathfrak{B}_p((x,\; a^*)\dr(y,\; b^*),\; (z,\; c^*)) &= \mathfrak{B}_p((y,\; b^*),\; (z,\; c^*) \bullet (x,\; a^*) - (x,\; a^*) \bullet (z,\; c^*)), \qquad\\
		\mathfrak{B}_p((x,\; a^*) \dl (y,\; b^*),\; (z,\; c^*)) &= \mathfrak{B}_p((x,\; a^*),\; (z,\; c^*) \bullet (y,\; b^*)),
	\end{align*}
	for all $x, y, z \in A$ and $a^*, b^*, c^* \in A^*$.
	A direct computation then yields
	\begin{align*}
		(x,\; a^*)\dr(y,\; b^*)&=\bigl(x \dr_A y + \alpha_\dr(a^*)y + \beta_\dr(b^*)x,\;
		a^*\dr_{A^*} b^* + l_\dr(x)b^* + r_\dr(y)a^*\bigr),\\
		(x,\; a^*) \dl (y,\; b^*) &= \bigl(x \dl_A y + \alpha_\dl(a^*)y + \beta_\dl(b^*)x,\;
		a^*\dl_{A^*} b^* + l_\dl(x)b^* + r_\dl(y)a^* \bigr),
	\end{align*}
	where
	\begin{align*}
		l_\dr &= L_{\dr_{A}}^*+L_{\dl_{A}}^*-R_{\dr_{A}}^*-R_{\dl_{A}}^*,
		&r_\dr&=R_{\dr_{A}}^*,
		&l_\dl&=R_{\dr_{A}}^*-L_{\dl_{A}}^*,
		&r_\dl&=-R_{\dr_{A}}^*-R_{\dl_{A}}^*, \\
		\alpha_\dr&=L_{\dr_{A^*}}^*+L_{\dl_{A^*}}^*-R_{\dr_{A^*}}^*-R_{\dl_{A^*}}^*,
		&\beta_\dr&=R_{\dr_{A^*}}^*,
		&\alpha_\dl&=R_{\dr_{A^*}}^*-L_{\dl_{A^*}}^*,
		&\beta_\dl&=-R_{\dr_{A^*}}^*-R_{\dl_{A^*}}^*.
	\end{align*}
	By Theorem~\ref{main}, it follows that
	\begin{equation*}
		(A, A^*; L_{\dr_{A}}^*\!+\!L_{\dl_{A}}^*\!-\!R_{\dr_{A}}^*\!-\!R_{\dl_{A}}^*,R_{\dr_{A}}^*,R_{\dr_{A}}^*\!-\!L_{\dl_{A}}^*, \!-R_{\dr_{A}}^*\!-\!R_{\dl_{A}}^*; L_{\dr_{A^*}}^*\!+\!L_{\dl_{A^*}}^*\!-\!R_{\dr_{A^*}}^*\!-\!R_{\dl_{A^*}}^*, R_{\dr_{A^*}}^*, R_{\dr_{A^*}}^*\!-\!L_{\dl_{A^*}}^*, \!-R_{\dr_{A^*}}^*\!-\!R_{\dl_{A^*}}^*)
	\end{equation*}
	is a matched pair of L-dendriform algebras.
\end{proof}

\begin{remark}\label{rmk:ldbeq}
	In~\cite{NiBai}, an L-dendriform bialgebra is characterized by a matched pair of pre-Lie algebras and, equivalently, by a Manin triple of pre-Lie algebras associated to a nondegenerate symmetric $2$-cocycle.
	Theorem~\ref{thm:mpeqv} then shows that an L-dendriform bialgebra admits an equivalent characterization in terms of a \emph{matched pair of L-dendriform algebras}, providing a purely L-dendriform characterization of L-dendriform bialgebras.
\end{remark}

%%%%%%%%%%%%%%%%%%%%%%%%%%%%%%%%%%%%%%%%%%%%%%%%%%%%%%%%%%%%%%%%%%%%%%
%%%%%%%%%%%%%%%%%        Unified products          %%%%%%%%%%%%%%%%%%%
%%%%%%%%%%%%%%%%%%%%%%%%%%%%%%%%%%%%%%%%%%%%%%%%%%%%%%%%%%%%%%%%%%%%%%
\section{Unified products and the extending structure problem}\label{unified}

Unified products describe L-dendriform algebra structures containing a prescribed L-dendriform subalgebra.
They generalize the bicrossed product of matched pairs from Section~\ref{matched} by allowing the chosen complementary vector space to fail to be an L-dendriform subalgebra.
We show that every L-dendriform algebra containing a prescribed L-dendriform subalgebra is isomorphic to some unified product.
We then classify these structures up to isomorphisms fixing that L-dendriform subalgebra pointwise.

\begin{definition}\label{def:unified}
    Let $(A, \dr_A, \dl_A)$ be an L-dendriform algebra and $V$ a vector space.
    An \textbf{extending structure of $A$ through $V$} is a system
    \begin{equation*}
    	\mathcal{U}(A,V)=\bigl(l_\dr,r_\dr,l_\dl,r_\dl;\;\alpha_\dr,\beta_\dr,\alpha_\dl,\beta_\dl;\;f_\dr,f_\dl;\;\diamond_\dr,\diamond_\dl\bigr),
    \end{equation*}
    consisting of linear maps
    \begin{equation*}
    	l_\dr,r_\dr,l_\dl,r_\dl:A\to\End(V),\qquad
    	\alpha_\dr,\beta_\dr,\alpha_\dl,\beta_\dl:V\to\End(A),
    \end{equation*}
    and bilinear maps
    \begin{equation*}
    	f_\dr,f_\dl:V\times V\to A,\qquad
    	\diamond_\dr,\diamond_\dl:V\times V \to V,
    \end{equation*}
    such that the vector space $A \oplus V$ equipped with the following bilinear operations
    \begin{equation}\label{uniprod}
        \begin{aligned}
            (x,\;u)\dr(y,\;v)&=\bigl(x\dr_A y+\alpha_\dr(u)y+\beta_\dr(v)x+f_\dr(u,v),\;
            u\diamond_\dr v+l_\dr(x)v+r_\dr(y)u\bigr),\\
            (x,\;u)\dl(y,\;v)&=\bigl(x\dl_A y+\alpha_\dl(u)y+\beta_\dl(v)x+f_\dl(u,v),\;
            u\diamond_\dl v+l_\dl(x)v+r_\dl(y)u\bigr).
        \end{aligned}
    \end{equation}
    is an L-dendriform algebra.
    In this case, the resulting L-dendriform
    algebra is denoted by $A\bowtie_{\mathcal{U}} V$, called the \textbf{unified product} of $\mathcal{U}(A, V)$.
    Two extending structures $\mathcal{U}(A,V)$ and $\mathcal{U}'(A,V)$ of $A$ through $V$ are called \textbf{equivalent}, denoted by $\mathcal{U} \sim \mathcal{U}'$,
    if there exist a linear map $\varphi:V\to A$ and a linear isomorphism $\psi: V \to V$ such that the map
    \begin{equation*}
    	\Theta:A\bowtie_{\mathcal{U}} V \to A\bowtie_{\mathcal{U}'} V,\qquad
    	\Theta(x,v)=\bigl(x+\varphi(v),\psi(v)\bigr)
    \end{equation*}
    is an isomorphism of L-dendriform algebras.
\end{definition}

\begin{example}\label{ex:extst}
	A matched pair of L-dendriform algebras $\bigl(A,B;\;l_\dr,r_\dr,l_\dl,r_\dl;\;\alpha_\dr,\beta_\dr,\alpha_\dl,\beta_\dl\bigr)$ can be regarded as an extending structure of $A$ through $B$ with $f_\dr=f_\dl=0$, $\diamond_\dr=\dr_B$ and $\diamond_\dl=\dl_B$.
	In particular, a module $(V;\;l_\dr,r_\dr,l_\dl,r_\dl)$ can be regarded as an extending structure of $A$ through $V$ with $\alpha_\dr=\beta_\dr=\alpha_\dl=\beta_\dl=0$, $f_\dr=f_\dl=0$ and $\diamond_\dr=\diamond_\dl=0$.
	Throughout, we regard a matched pair of L-dendriform algebras and a module of $A$, as extending structures in this sense.
\end{example}

\begin{proposition}\label{prop:unified}
    Let $(A, \dr_A, \dl_A)$ be an L-dendriform algebra, $V$ a vector space, and let
    \begin{equation*}
    	l_\dr,r_\dr,l_\dl,r_\dl:A\to\End(V),\quad
    	\alpha_\dr,\beta_\dr,\alpha_\dl,\beta_\dl:V\to\End(A), \quad f_\dr,f_\dl:V \times V\to A,\quad
    	\diamond_\dr,\diamond_\dl:V \times V\to V,
    \end{equation*}
    be (bi)linear maps.
    Then
    \begin{equation*}
    	\mathcal{U}(A,V)=\bigl(l_\dr,r_\dr,l_\dl,r_\dl;\;\alpha_\dr,\beta_\dr,\alpha_\dl,\beta_\dl;\;f_\dr,f_\dl;\;\diamond_\dr,\diamond_\dl\bigr)
    \end{equation*}
    is an extending structure of $A$ through $V$ if and only if the following conditions hold:
    \begin{enumerate}[label=(\roman*)]
        \item $(V; l_\dr,r_\dr,l_\dl,r_\dl)$ is a module of $(A, \dr_A, \dl_A)$;
        \item the conditions \eqref{C1}--\eqref{C5} of Definition~\ref{def:matched} hold, with $B$ replaced by $V$ (these conditions do not involve the operations of $B$);
        \item the conditions \eqref{U1}--\eqref{U14} of Appendix~\ref{app:unified} hold.
    \end{enumerate}
\end{proposition}
\begin{proof}
    By multilinearity, it suffices to check \eqref{L1}--\eqref{L2} on triples whose entries lie in $A$ or $V$.
    For the all-$A$ triples, the $A$-components give the defining identities of $A$, while the $V$-components vanish.
    For the triples with two entries in $A$ and one in $V$, the $A$-components give \eqref{C1}--\eqref{C5}, and the $V$-components give \eqref{M1}--\eqref{M5}.
    For the triples with one entry in $A$ and two in $V$, both components give conditions, which are exactly \eqref{U1}--\eqref{U10}.
    For the triples with all entries in $V$, both components give conditions, which are exactly \eqref{U11}--\eqref{U14}.
    The detailed correspondence is recorded in Table~\ref{tab:unified} of Appendix~\ref{app:unified}.
\end{proof}

\begin{theorem}\label{thm:universal}
    Let $(E, \dr_E, \dl_E)$ be an L-dendriform algebra, $A$ an L-dendriform subalgebra of $E$ and $V$ a vector space complement of $A$ in $E$.
    Then there exists an extending structure $\mathcal{U}(A,V)$ of $A$ through $V$ such that the linear map defined by
    \[
        \Phi:A\bowtie_{\mathcal{U}} V\to E,\qquad \Phi(x,\;v)=x+v,
    \]
    is an isomorphism of L-dendriform algebras.
\end{theorem}
\begin{proof}
    Let $p_A: E\to A$ be the projection onto $A$ along $V$, and let $p_V=\id_E-p_A:E\to V$.
    For all $x, y \in A$ and $u, v \in V$, define (bi)linear maps
    \begin{equation*}
    	l_\dr,r_\dr,l_\dl,r_\dl:A\to\End(V),\quad
    	\alpha_\dr,\beta_\dr,\alpha_\dl,\beta_\dl:V\to\End(A), \quad f_\dr,f_\dl:V \times V\to A,\quad
    	\diamond_\dr,\diamond_\dl:V \times V\to V,
    \end{equation*}
    by
    \begin{align*}
        l_\dr(x)v&=p_V(x\dr_E v), & r_\dr(y)v&=p_V(v\dr_E y), &
        l_\dl(x)v&=p_V(x\dl_E v), & r_\dl(y)v&=p_V(v\dl_E y),\\
        \alpha_\dr(u)x&=p_A(u\dr_E x), & \beta_\dr(v)x&=p_A(x\dr_E v), &
        \alpha_\dl(u)x&=p_A(u\dl_E x), & \beta_\dl(v)x&=p_A(x\dl_E v),\\
        f_\dr(u,v)&=p_A(u\dr_E v), & f_\dl(u,v)&=p_A(u\dl_E v), &
        u\diamond_\dr v&=p_V(u\dr_E v), & u\diamond_\dl v&=p_V(u\dl_E v).
    \end{align*}

    Define two binary operations $\dr$ and $\dl$ on $A \oplus V$ by \eqref{uniprod}.
    Then, for all $x, y \in A$ and $u, v \in V$,
    \begin{align*}
        &\Phi\bigl((x,\;u)\dr(y,\;v)\bigr) \\
        =\;&x\dr_A y+\alpha_\dr(u)y+\beta_\dr(v)x+f_\dr(u,v)
        +u\diamond_\dr v+l_\dr(x)v+r_\dr(y)u\\
        =\;&x\dr_E y+p_A(u\dr_E y)+p_A(x\dr_E v)+p_A(u\dr_E v)
        +p_V(u\dr_E v)+p_V(x\dr_E v)+p_V(u\dr_E y)\\
        =\;&x\dr_E y+u\dr_E y+x\dr_E v+u\dr_E v=(x+u)\dr_E(y+v),
    \end{align*}
    and similarly $\Phi\bigl((x,\;u)\dl(y,\;v)\bigr) = (x+u) \dl_E (y+v)$.
    Since $\Phi$ is a linear isomorphism of vector spaces, $(A \oplus V, \dr, \dl)$ is an L-dendriform algebra isomorphic to $(E, \dr_E, \dl_E)$.
    Hence,
    \begin{equation*}
    	\mathcal{U}(A,V)=\bigl(l_\dr,r_\dr,l_\dl,r_\dl;\;\alpha_\dr,\beta_\dr,\alpha_\dl,\beta_\dl;\;f_\dr,f_\dl;\;\diamond_\dr,\diamond_\dl\bigr)
    \end{equation*}
    is an extending structure of $A$ through $V$.
\end{proof}

\begin{example}\label{ex:str}
	Let $(E,\dr,\dl)$ be the four-dimensional L-dendriform algebra of Example~\ref{subsec:matched}.
	Set
	\begin{equation*}
		A=\mathrm{span}(e_1,e_2),\qquad V=\mathrm{span}(v_1,\,v_2),
	\end{equation*}
	where $v_1=f_2$ and $v_2=e_2+f_1$.
	Then $E=A\oplus V$ (as vector spaces).
	Since $v_2 \dr v_2 = e_2 \notin V$, $V$ is not an L-dendriform subalgebra of $E$.
	The extending structure $\mathcal{U}(A, V)$ induced by the projection $E\to A$ along $V$ as in Theorem~\ref{thm:universal} has
	\begin{equation*}
		f_\dr(v_2,v_2)=e_2,\qquad f_\dl(v_2,v_1)=f_\dl(v_2,v_2)=-e_2,
	\end{equation*}
	and the associated unified product $A\bowtie_{\mathcal{U}}V$ has the following nonzero products with all other products being zero:
	\begin{align*}
	e_2\dr e_2&=e_2,&\qquad e_2\dr v_1&=v_1,\\
	e_2\dr v_2&=e_2,&\qquad v_1\dr e_1&=e_1,\\
	v_1\dr e_2&=v_1,&\qquad v_1\dr v_1&=v_1,\\
	v_1\dr v_2&=v_1,&\qquad v_2\dr e_2&=e_2,\\
	v_2\dr v_1&=v_1,&\qquad v_2\dr v_2&=e_2,\\
	e_1\dl e_2&=e_1,&\qquad e_1\dl v_1&=e_1-e_2+v_2,\\
	e_1\dl v_2&=e_1,&\qquad v_2\dl e_2&=v_2-e_2,\\
	v_2\dl v_1&=v_2-e_2,&\qquad v_2\dl v_2&=v_2-e_2.
	\end{align*}
	By Theorem~\ref{thm:universal}, $A\bowtie_{\mathcal{U}}V\cong E$, while Example~\ref{subsec:matched} demonstrates that $E$ factorizes through $A$ and the L-dendriform subalgebra complement $B=\mathrm{span}(f_1,f_2)$.
	Since $V$ is closed under neither $\dr$ nor $\dl$, some products of two elements in $V$ have nonzero $A$-components, namely $f_\dr(v_2,v_2)=e_2$ and $f_\dl(v_2,v_1)=f_\dl(v_2,v_2)=-e_2$.
	For $B$ these maps vanish, and the $A$-components measure the failure of this complement to be an L-dendriform subalgebra.
	Hence, $f_\dr$ and $f_\dl$ encode the choice of complement: different complements have different $f$-maps.
\end{example}

Let $A$ be an L-dendriform algebra and $E$ a vector space with $A\subseteq E$.
Denote by $\mathrm{EXT}(E,A)$ the set of L-dendriform algebra structures on $E$ extending the given L-dendriform algebra structure on $A$, modulo an L-dendriform algebra isomorphism $\varphi$ with $\varphi|_A=\id_A$.

\begin{theorem}\label{thm:ES}
    Let $A$ be an L-dendriform algebra, $E$ a vector space containing $A$ as a subspace, and $V$ a complement of $A$ in $E$. Then the map
    \begin{equation*}
    	\{\text{extending structures of }A\text{ through }V\}/\sim\;\;\longrightarrow\;\;\mathrm{EXT}(E,A),\qquad
    	[\mathcal{U}(A,V)]\longmapsto [A \bowtie_\mathcal{U} V]
    \end{equation*}
    is a bijection.
\end{theorem}
\begin{proof}
  Firstly, we check that the map is well-defined. In fact, if $\mathcal{U}\sim\mathcal{U}'$,
    then there exists an isomorphism of L-dendriform algebras $\Theta: A\bowtie_{\mathcal{U}} V \to A\bowtie_{\mathcal{U}'} V$ with the form $\Theta(x,\;v) = (x+\varphi(v),\;\psi(v))$ so that $\Theta(x,\; 0) = (x,\; 0)$ for all $x \in A$.
    Hence, $A\bowtie_{\mathcal{U}} V$ and $A\bowtie_{\mathcal{U}'} V$ determine the same element of $\mathrm{EXT}(E,A)$.

    Second,  let $(E, \dr_E, \dl_E)$ be an L-dendriform algebra containing $A$ as an L-dendriform subalgebra.
    By Theorem~\ref{thm:universal}, there is an extending structure $\mathcal{U}(A,V)$ and an isomorphism of L-dendriform algebras $\Phi:A\bowtie_\mathcal{U} V \to E$ such that $\Phi(x,\; 0) = x$ for all $x \in A$.
    Hence, $(E, \dr_E, \dl_E)$ is the image of $[\mathcal{U}(A, V)]$. Then the map is surjective.

    Third,  let $\Theta:A\bowtie_\mathcal{U} V\to A\bowtie_{\mathcal{U}'}V$ be an isomorphism of
    L-dendriform algebras such that $\Theta(x,\; 0) = (x,\; 0)$ for all $x \in A$.
    Write $\Theta(0,\;v)=(\varphi(v),\;\psi(v))$ with linear maps $\varphi:V\to A$ and $\psi:V\to V$.
    Then, for all $x \in A$ and $v \in V$,
    \begin{equation*}
    	\Theta(x,\;v)=\Theta(x,\;0)+\Theta(0,\;v)=\bigl(x+\varphi(v),\;\psi(v)\bigr).
    \end{equation*}
   Hence the map is injective.  Since $\Theta$ is bijective, $\psi$ is a linear isomorphism.
    Thus, $\mathcal{U}\sim\mathcal{U}'$.
\end{proof}

\begin{proposition}\label{prop:equivexplicit}
	Let $(A, \dr_A, \dl_A)$ be an L-dendriform algebra, $V$ a vector space, and let
	\begin{align*}
		\mathcal{U}(A,V)&=\bigl(l_\dr,r_\dr,l_\dl,r_\dl;\;\alpha_\dr,\beta_\dr,\alpha_\dl,\beta_\dl;\;f_\dr,f_\dl;\;\diamond_\dr,\diamond_\dl\bigr), \\
		\mathcal{U}'(A,V)&=\bigl(l_\dr',r_\dr',l_\dl',r_\dl';\;\alpha_\dr',\beta_\dr',\alpha_\dl',\beta_\dl';\;f_\dr',f_\dl';\;\diamond_\dr',\diamond_\dl'\bigr),
	\end{align*}
	be two extending structures of $A$ through $V$.
	Let $\varphi:V\to A$ and $\psi:V\to V$ be linear maps, and set
    \begin{equation*}
    	\Theta:A\bowtie_\mathcal{U} V\to A\bowtie_{\mathcal{U}'} V,\qquad
    	\Theta(x,\;v)=\bigl(x+\varphi(v),\;\psi(v)\bigr), \qquad \forall x \in A, v \in V.
    \end{equation*}
    Then $\Theta$ is a homomorphism of L-dendriform algebras if and only if the following four identities hold for all $x,y\in A$ and $u,v\in V$:
    \begin{equation}\tag{E1}\label{E1}
        \begin{aligned}
            &\alpha_\dr(u)y-\alpha'_\dr(\psi(u))y+\beta_\dr(v)x-\beta'_\dr(\psi(v))x
            +f_\dr(u,v)-f'_\dr(\psi(u),\psi(v))\\
            &\qquad+\varphi(u\diamond_\dr v)+\varphi(l_\dr(x)v)-x\dr_A\varphi(v)
            +\varphi(r_\dr(y)u)-\varphi(u)\dr_A y\\
            &\qquad-\varphi(u)\dr_A\varphi(v)-\alpha'_\dr(\psi(u))\varphi(v)
            -\beta'_\dr(\psi(v))\varphi(u)=0,
        \end{aligned}
    \end{equation}
    \begin{equation}\tag{E2}\label{E2}
        \begin{aligned}
            &\psi(u\diamond_\dr v)-\psi(u)\diamond'_\dr\psi(v)
            +\psi(l_\dr(x)v)-l'_\dr(x)\psi(v)\\
            &\qquad+\psi(r_\dr(y)u)-r'_\dr(y)\psi(u)
            -l'_\dr(\varphi(u))\psi(v)-r'_\dr(\varphi(v))\psi(u)=0,
        \end{aligned}
    \end{equation}
    \begin{equation}\tag{E3}\label{E3}
        \begin{aligned}
            &\alpha_\dl(u)y-\alpha'_\dl(\psi(u))y+\beta_\dl(v)x-\beta'_\dl(\psi(v))x
            +f_\dl(u,v)-f'_\dl(\psi(u),\psi(v))\\
            &\qquad+\varphi(u\diamond_\dl v)+\varphi(l_\dl(x)v)-x\dl_A\varphi(v)
            +\varphi(r_\dl(y)u)-\varphi(u)\dl_A y\\
            &\qquad-\varphi(u)\dl_A\varphi(v)-\alpha'_\dl(\psi(u))\varphi(v)
            -\beta'_\dl(\psi(v))\varphi(u)=0,
        \end{aligned}
    \end{equation}
    \begin{equation}\tag{E4}\label{E4}
        \begin{aligned}
            &\psi(u\diamond_\dl v)-\psi(u)\diamond'_\dl\psi(v)
            +\psi(l_\dl(x)v)-l'_\dl(x)\psi(v)\\
            &\qquad+\psi(r_\dl(y)u)-r'_\dl(y)\psi(u)
            -l'_\dl(\varphi(u))\psi(v)-r'_\dl(\varphi(v))\psi(u)=0.
        \end{aligned}
    \end{equation}
    Moreover, $\Theta$ is an isomorphism of L-dendriform algebras if and only if $\psi$ is bijective in addition.
\end{proposition}

\begin{proof}
    Expanding the equality
    \begin{equation*}
    	\Theta\bigl((x,\;u)\dr(y,\;v)\bigr)=\Theta(x,\;u)\dr'\Theta(y,\;v),
    \end{equation*}
    and comparing the $A$- and $V$-components yields \eqref{E1} and \eqref{E2}.
    The same computation for $\dl$ yields \eqref{E3} and \eqref{E4}.
    The last assertion is immediate because $\Theta$ is bijective if and only if $\psi$ is.
\end{proof}

\begin{example}\label{ex:equiv}
    Let $A = V$ be the two-dimensional L-dendriform algebra in Example~\ref{ex:2dim}, with $e_2 \dr e_2=e_2$ and $e_1\dl e_2=e_1$.
    Then both
    \begin{align*}
    	\mathcal{U}(A, V) &= \bigl(0,0,0,0;\;0,0,0,0;\;0,0;\;\dr,\dl\bigr), \\
    	\mathcal{U}'(A, V) &=\bigl(0,0,0,0;\;0,0,\alpha'_\dl,0;\;f'_\dr,0;\;\dr,\dl\bigr),
    \end{align*}
    are extending structures of $A$ through $V$,
    here $\alpha'_\dl$ and $f'_\dr$ are zero except $f'_\dr(e_2,e_2)=e_1$ and $\alpha'_\dl(e_2)e_2=-e_1$.
	Set $\varphi:V\to A$ by $\varphi(e_1)=0$ and $\varphi(e_2)=e_1$, and set $\psi=\id_V$.
	Then \eqref{E1}--\eqref{E4} hold.
	Hence, $\mathcal{U}\sim\mathcal{U}'$ under the isomorphism $\Theta(x,u) = (x + \varphi(u), u)$.
    However, $(0,e_2)\dr'(0,e_2)=(e_1,e_2)$ has a nonzero $A$-component, i.e., the chosen copy of $V$ is not an L-dendriform subalgebra of $A\bowtie_{\mathcal{U}'}V$.
    Thus, the unified product $A\bowtie_{\mathcal{U}}V$, which is the direct sum of the L-dendriform algebras $A$ and $V$, determines the same element of $\mathrm{EXT}(E, A)$ as the unified product $A\bowtie_{\mathcal{U}'}V$, in which the prescribed complement is not closed under the operations.
\end{example}

%%%%%%%%%%%%%%%%%%%%%%%%%%%%%%%%%%%%%%%%%%%%%%%%%%%%%%%%%%%%%%%%%%%%%%
%%%%%%%%%%%%%%%%%          Deformation maps          %%%%%%%%%%%%%%%%%
%%%%%%%%%%%%%%%%%%%%%%%%%%%%%%%%%%%%%%%%%%%%%%%%%%%%%%%%%%%%%%%%%%%%%%
\section{Classifying complements and deformation maps}\label{complements}

The factorization problem of Section~\ref{matched} starts with two prescribed algebras and constructs an algebra containing them as complementary subalgebras.
In this section we fix an inclusion $A\subseteq E$ and classify the L-dendriform subalgebras which complement $A$.
We use the unified product from Section~\ref{unified} to include the possibility that an initial vector space complement is not a subalgebra.

\begin{definition}\label{def:complement}
    Let $A$ be an L-dendriform subalgebra of an L-dendriform algebra $E$.
    An \textbf{$A$-complement} of $E$ is an L-dendriform subalgebra $C$ of $E$ such that $E=A\oplus C$ as vector spaces.
    Denote by $\mathrm{Comp}_A(E)$ the set of $A$-complements of $E$ and by $\mathcal{C}(E,A)$ the set of their isomorphism classes as L-dendriform algebras.
\end{definition}

Fix a vector space decomposition $E=A\oplus V$.
By Theorem~\ref{thm:universal}, we can identify $E$ with the unified product $A\bowtie_{\mathcal{U}}V$ associated with this decomposition.
Note that $V$ need not be an L-dendriform subalgebra.
In this section, we follow the deformation map approach to complements developed in~\cite{AgoreMilitaruCC,AgoreCC}.

\begin{definition}\label{def:deformation-map}
	Let $(A, \dr_A, \dl_A)$ be an L-dendriform algebra, $V$ a vector space, and
	\begin{equation*}
		\mathcal{U}(A,V)=\bigl(l_\dr,r_\dr,l_\dl,r_\dl;\;\alpha_\dr,\beta_\dr,\alpha_\dl,\beta_\dl;\;f_\dr,f_\dl;\;\diamond_\dr,\diamond_\dl\bigr),
	\end{equation*}
	an extending structure of $A$ through $V$.
	A linear map $d:V \to A$ is called a \textbf{deformation map of $\mathcal{U}(A, V)$} if for all $u, v \in V$,
    \begin{equation}\label{eq:deformation}
        \begin{aligned}
            d(u\diamond_\dr^d v)&=d(u)\dr_A d(v)+\alpha_\dr(u)d(v)+\beta_\dr(v)d(u)+f_\dr(u,v),\\
            d(u\diamond_\dl^d v)&=d(u)\dl_A d(v)+\alpha_\dl(u)d(v)+\beta_\dl(v)d(u)+f_\dl(u,v),
        \end{aligned}
    \end{equation}
    where $u \diamond_\dr^d v$ and $u \diamond_\dl^d v$ are defined by
    \begin{equation}\label{eq:deformed-V}
    	\begin{aligned}
    		u\diamond_\dr^d v&=u\diamond_\dr v+l_\dr(d(u))v+r_\dr(d(v))u,\\
    		u\diamond_\dl^d v&=u\diamond_\dl v+l_\dl(d(u))v+r_\dl(d(v))u.
    	\end{aligned}
    \end{equation}
    The set of deformation maps of $\mathcal{U}(A, V)$ is denoted by $\mathcal{D}(\mathcal{U})$, and for $d\in\mathcal{D}(\mathcal{U})$ we write $V^d$ for the vector space $V$ endowed with the operations given by \eqref{eq:deformed-V}.
\end{definition}

The following result presents a transformation of an extending structure into another via an arbitrary linear map.
In particular, when this map is a deformation map, the transformed data form a matched pair of L-dendriform algebras, yielding a factorization through two complementary L-dendriform subalgebras.

\begin{proposition}\label{prop:change-complement}
	Let $A$ be an L-dendriform algebra, $V$ a vector space, $\mathcal{U}(A,V)$ an extending structure of $A$ through $V$, and $E=A\bowtie_{\mathcal{U}}V$ the unified product of $\mathcal{U}$.
	Let $d: V \to A$ be a linear map.
	Define linear maps by
	\begin{equation}\label{eq:transported-actions}
		\begin{aligned}
			l_\star^d(x)v&=l_\star(x)v,\qquad r_\star^d(x)u=r_\star(x)u,\\
			\alpha_\star^d(u)x&=\alpha_\star(u)x+d(u)\star_A x-d(r_\star(x)u),\\
			\beta_\star^d(v)x&=\beta_\star(v)x+x\star_A d(v)-d(l_\star(x)v),\\
			f_\star^d(u,v)&=d(u)\star_A d(v)+\alpha_\star(u)d(v)+\beta_\star(v)d(u)+f_\star(u,v)-d(u\diamond_\star^d v),\\
			u\diamond_\star^d v&=u\diamond_\star v+l_\star(d(u))v+r_\star(d(v))u,
		\end{aligned}
	\end{equation}
	where the index $\star\in\{\dr,\dl\}$ means that the corresponding formula is imposed separately for the two operations.
	Then
	\begin{equation*}
		\mathcal{U}^d(A,V)=\bigl(l^d_\dr,r^d_\dr,l^d_\dl,r^d_\dl;\;\alpha^d_\dr,\beta^d_\dr,\alpha^d_\dl,\beta^d_\dl;\;f^d_\dr,f^d_\dl;\;\diamond^d_\dr,\diamond^d_\dl\bigr)
	\end{equation*}
	is an extending structure of $A$ through $V$, and the linear map defined by
	\begin{equation*}
		\Gamma_d:A\bowtie_{\mathcal{U}^d}V\to A\bowtie_{\mathcal{U}}V,
		\qquad \Gamma_d(x,\;u)=(x+d(u),\;u),
	\end{equation*}
	is an isomorphism of L-dendriform algebras fixing $A$ pointwise.
	In particular, if $d\in\mathcal{D}(\mathcal{U})$, then $f_\dr^d=f_\dl^d=0$, and the extending structure $\mathcal{U}^d(A,V)$ reduces to a matched pair of L-dendriform algebras
	\begin{equation*}
		\bigl(A, V^d;\;l^d_\dr,r^d_\dr,l^d_\dl,r^d_\dl;\;\alpha^d_\dr,\beta^d_\dr,\alpha^d_\dl,\beta^d_\dl\bigr).
	\end{equation*}
	Thus, $E$ admits a factorization $E\cong A\bowtie_{l^d_\dr,r^d_\dr,l^d_\dl,r^d_\dl}^{\alpha^d_\dr,\beta^d_\dr,\alpha^d_\dl,\beta^d_\dl} V^d$.
\end{proposition}
\begin{proof}
	For all $x, y \in A$ and $u, v \in V$, we have
	\begin{align*}
		&\Gamma_d((x,\;0) \star^d (y,\;0)) = (x\star_A y,\; 0) = \Gamma_d(x,\; 0) \star \Gamma_d(y,\; 0), \\
		&\Gamma_d((x,\;0) \star^d (0,\; v)) = (\beta^d_\star(v) x + d(l^d_\star(x)v),\; l^d_\star(x)v) =(\beta_\star(v)x + x \star_A d(v),\;l_\star(x)v)\\
		=\; &(x,\; 0) \star (d(v),\; v)=\Gamma_d(x,\; 0) \star \Gamma_d(0,\; v), \\
		&\Gamma_d((0,\; u) \star^d (y,\; 0)) = (\alpha^d_\star(u) y + d(r^d_\star(y)u),\; r^d_\star(y)u) =(\alpha_\star(u)y + d(u) \star_A y,\; r_\star(y)u)\\
		=\; &(d(u),\; u) \star (y,\; 0)=\Gamma_d(0,\; u) \star \Gamma_d(y,\; 0),\\
		&\Gamma_d((0,\; u) \star^d (0,\; v)) = (f^d_\star(u, v) + d(u \diamond^d_\star v),\; u \diamond^d_\star v) \\
		=\; &(d(u)\star_A d(v)+\alpha_\star(u)d(v)+\beta_\star(v)d(u)+f_\star(u,v),\; u\diamond_\star v+l_\star(d(u))v+r_\star(d(v))u)\\
		=\; &(d(u),\; u) \star (d(v),\; v)=\Gamma_d(0,\; u) \star \Gamma_d(0,\; v).
	\end{align*}
	Since $\Gamma_d$ is a linear isomorphism and $A\bowtie_{\mathcal{U}}V$ is an L-dendriform algebra,
	the identities \eqref{L1} and \eqref{L2} pull back to $A\bowtie_{\mathcal{U}^d}V$ along $\Gamma_d$.
	Hence, $A\bowtie_{\mathcal{U}^d}V$ is an L-dendriform algebra and $\Gamma_d$ is an isomorphism of L-dendriform algebras.
	
	If $d\in\mathcal{D}(\mathcal{U})$, then $f_\dr^d=f_\dl^d=0$ by \eqref{eq:deformation}.
	Both the copy of $A$ and $V^d$ in $A\bowtie_{\mathcal{U}^d}V$ are then L-dendriform subalgebras.
	Moreover, by Theorem~\ref{main}, $\bigl(A, V^d;\;l^d_\dr,r^d_\dr,l^d_\dl,r^d_\dl;\;\alpha^d_\dr,\beta^d_\dr,\alpha^d_\dl,\beta^d_\dl\bigr)$ is a matched pair of L-dendriform algebras such that $A\bowtie_{\mathcal{U}^d}V = A\bowtie_{l^d_\dr,r^d_\dr,l^d_\dl,r^d_\dl}^{\alpha^d_\dr,\beta^d_\dr,\alpha^d_\dl,\beta^d_\dl} V^d$.
\end{proof}

Let $d: V \to A$ be a linear map.
Denote the \textbf{graph} of $d$ by
\begin{equation*}
	G_d = \{(d(u),\; u) \mid u \in V\}.
\end{equation*}
\begin{lemma}\label{lem:graph-linear}
	Let $A$ and $V$ be vector spaces.
	Then every vector space complement $C$ of $A$ in $A \oplus V$ is the graph $G_d$ of a unique linear map $d: V \to A$.
	Conversely, every such $G_d$ is a vector space complement of $A$.
\end{lemma}
\begin{proof}
	Let $p_A,p_V$ be the coordinate projections of $A\oplus V$. For a complement $C$, the map $p_V|_C:C\to V$ is bijective: it is injective since $p_V(c)=0$ forces $c\in A\cap C=\{0\}$, and surjective since every $(0,\;u)=(a,\;0)+c$ with $a\in A$ and $c\in C$ gives $p_V(c)=u$.
	Put $j=(p_V|_C)^{-1}$ and $d=p_Aj$. Since $p_Vj=\id_V$, we have $j(u)=(d(u),\;u)$ for every $u\in V$.
	Therefore, $C=j(V)=G_d$.
	
	For the uniqueness, suppose that $G_d=G_e$; then $(d(u),\;u)=(e(v),\;v)$ forces $v=u$, whence $d=e$.
	Finally, for any linear $d$ we have $G_d\cap A=\{0\}$ and $(a,\;u)=(a-d(u),\;0)+(d(u),\;u)\in A+G_d$.
	Thus $A\oplus V=A\oplus G_d$, and $G_d$ is a vector space complement of $A$.
\end{proof}

\begin{theorem}\label{thm:graph-complements}
	Let $A$ be an L-dendriform algebra, $V$ a vector space, and $\mathcal{U}(A,V)$ an extending structure of $A$ through $V$.
    For a linear map $d:V\to A$, the following conditions are equivalent:
    \begin{enumerate}[label=(\roman*)]
        \item $d\in\mathcal{D}(\mathcal{U})$;
        \item $G_d$ is an L-dendriform subalgebra of $A\bowtie_{\mathcal{U}}V$;
        \item $G_d$ is an $A$-complement of $A\bowtie_{\mathcal{U}}V$.
    \end{enumerate}
    When these conditions hold, $V^d$ is an L-dendriform algebra and
    \begin{equation*}
    	\gamma_d:V^d\longrightarrow G_d,\qquad \gamma_d(u)=(d(u),\;u),
    \end{equation*}
    is an isomorphism of L-dendriform algebras.
    In particular, the map
    \begin{equation*}
    	\mathcal{D}(\mathcal{U})\longrightarrow\mathrm{Comp}_A(A\bowtie_{\mathcal{U}}V),\qquad d\longmapsto G_d,
    \end{equation*}
    is a bijection.
\end{theorem}
\begin{proof}
	Let $(E=A\bowtie_{\mathcal{U}}V, \dr_E, \dl_E)$ be the unified product of $\mathcal{U}(A, V)$.
    For all $u,v\in V$,
    \begin{align*}
        \gamma_d(u) \dr_E \gamma_d(v)
        &=\bigl(d(u)\dr_A d(v)+\alpha_\dr(u)d(v)
            +\beta_\dr(v)d(u)+f_\dr(u,v),\; u\diamond_\dr^d v\bigr),\\
        \gamma_d(u)\dl_E\gamma_d(v)
        &=\bigl(d(u)\dl_A d(v)+\alpha_\dl(u)d(v)
            +\beta_\dl(v)d(u)+f_\dl(u,v),\; u\diamond_\dl^d v\bigr).
    \end{align*}
    Note that a vector $(x,\;u)$ lies in $G_d$ exactly when $x=d(u)$.
    Hence both $\gamma_d(u)\dr_E\gamma_d(v)\in G_d$ and $\gamma_d(u)\dl_E\gamma_d(v)\in G_d$ hold if and only if \eqref{eq:deformation} holds.
    This proves the equivalence of (i) and (ii).
    By Lemma~\ref{lem:graph-linear}, $G_d$ is always a vector space complement of $A$;
    hence (ii) and (iii) are equivalent as well.

    Assume now that $d\in\mathcal{D}(\mathcal{U})$.
    The previous calculations then show that
    \begin{equation*}
    	\gamma_d(u)\dr_E\gamma_d(v)=\gamma_d(u\diamond_\dr^d v), \qquad
    	\gamma_d(u)\dl_E\gamma_d(v)=\gamma_d(u\diamond_\dl^d v), \qquad
    	\forall u, v \in V.
    \end{equation*}
    Since $\gamma_d:V^d\to G_d$ is bijective, and $E$ is an L-dendriform algebra, the identities \eqref{L1} and \eqref{L2} pull back to $V^d$ along $\gamma_d$.
    Hence, $V^d$ is an L-dendriform algebra and $\gamma_d$ is an isomorphism of L-dendriform algebras.

    Finally, by Lemma~\ref{lem:graph-linear}, the underlying vector space of every $A$-complement $C$ of $A\bowtie_{\mathcal{U}}V$ has the form $G_d$ for a unique linear map $d: V \to A$.
    Since $C$ is an L-dendriform subalgebra, the equivalence of (i) and (ii) gives $d\in\mathcal{D}(\mathcal{U})$.
    The correspondence $d\mapsto G_d$ is thus a bijection.
\end{proof}

\begin{definition}\label{def:deformation-equivalence}
    Let $\mathcal{U}$ be an extending structure of $A$ through $V$.
    For $d, e\in\mathcal{D}(\mathcal{U})$, write $d\equiv e$ if there is a linear isomorphism $\sigma:V\to V$ such that, for every $u,v\in V$,
    \begin{equation}\label{eq:equiv-deformation}
    	\begin{aligned}
    		\sigma\bigl(u\diamond_\dr v+l_\dr(d(u))v+r_\dr(d(v))u\bigr)
    		&=\sigma(u)\diamond_\dr\sigma(v) +l_\dr(e(\sigma(u)))\sigma(v)
    		+r_\dr(e(\sigma(v)))\sigma(u), \\
    		\sigma\bigl(u\diamond_\dl v+l_\dl(d(u))v+r_\dl(d(v))u\bigr)
    		&=\sigma(u)\diamond_\dl\sigma(v) +l_\dl(e(\sigma(u)))\sigma(v)
    		+r_\dl(e(\sigma(v)))\sigma(u).
    	\end{aligned}
    \end{equation}
\end{definition}

\begin{theorem}\label{thm:classifying-complements}
    Let $A$ be an L-dendriform algebra, $V$ a vector space, $\mathcal{U}(A,V)$ an extending structure of $A$ through $V$, and $E=A\bowtie_{\mathcal{U}}V$ the unified product of $\mathcal{U}$.
    Then the relation $\equiv$ is an equivalence relation on $\mathcal{D}(\mathcal{U})$, and the map
    \begin{equation}\label{eq:CC-bijection}
        \mathcal{D}(\mathcal{U})/{\equiv}\ \longrightarrow\ \mathcal{C}(E,A),
        \qquad [d]\longmapsto [G_d]=[V^d],
    \end{equation}
    is a bijection.
    Thus, the number of isomorphism classes of $A$-complements is
    \begin{equation*}
    	[E:A]_{\mathrm{LD}}:=|\mathcal C(E,A)|
    	=|\mathcal{D}(\mathcal{U})/{\equiv}|,
    \end{equation*}
    where the cardinality is allowed to be zero or infinite.
\end{theorem}
\begin{proof}
    We first verify the equivalence relation explicitly. Reflexivity is immediate with $\sigma=\id_V$.
    If $d \equiv e$ via $\sigma$, then $e \equiv d$ via $\sigma^{-1}$, which proves symmetry.
    For transitivity, suppose that $d \equiv e$ via $\sigma$ and that $e\equiv h$ via $\tau$.
    Then, $d \equiv h$ via $\tau\sigma$.
    Hence, $\equiv$ is an equivalence relation.

    Next, by Proposition~\ref{prop:change-complement} and Theorem~\ref{thm:graph-complements}, $G_d$ and $V^d$ determine the same element in $\mathcal C(E,A)$.
    Moreover, for all $u, v \in V$, it follows from \eqref{eq:deformed-V} that \eqref{eq:equiv-deformation} holds if and only if
    \begin{equation*}
    	\sigma(u\diamond_\dr^d v)=\sigma(u)\diamond_\dr^e\sigma(v),\qquad
    	\sigma(u\diamond_\dl^d v)=\sigma(u)\diamond_\dl^e\sigma(v).
    \end{equation*}
    That is, $d\equiv e$ via $\sigma$ if and only if $\sigma: V^d \to V^e$ is an isomorphism of L-dendriform algebras.
    Hence, the map is well-defined.
    It is surjective because every $A$-complement has the form $G_d$ for a unique deformation map $d$.
    To prove injectivity, suppose that $V^d$ and $V^e$ are isomorphic under $\sigma$.
    Then the preceding discussion shows that $d \equiv e$ via $\sigma$.
    This establishes the bijection together with the corresponding cardinality statement.
\end{proof}

\begin{proposition}\label{prop:CC-splitting}
    Let $A$ be an L-dendriform algebra, $V$ a vector space, $\mathcal{U}(A,V)$ an extending structure of $A$ through $V$ and $E = A \bowtie_{\mathcal{U}}V$ the unified product of $\mathcal{U}$.
    Let $W$ be another vector space complement of $A$ in $E$, and let $\mathcal{U}_W(A, W)$ be the extending structure of $A$ through $W$ induced by the decomposition $E=A\oplus W$ via Theorem~\ref{thm:universal}.
    Then the sets $\mathcal{D}(\mathcal{U})/{\equiv}$ and $\mathcal{D}(\mathcal{U}_W)/{\equiv}$ are canonically identified through the L-dendriform subalgebra of $E$ they represent in $\mathcal{C}(E,A)$.
    More explicitly, write $W = G_h$ for a unique linear map $h: V \to A$ and set $j_h: V \to W,\; u \mapsto (h(u),\; u)$ for all $u \in V$,
    then the map
    \begin{equation*}
    	\mathcal{D}(\mathcal{U}) \longrightarrow \mathcal{D}(\mathcal{U}_W), \qquad d \longmapsto \widetilde{d}, \;\;\text{ where }\;\; \widetilde{d}(j_h(u))=d(u)-h(u),\;\; \forall u \in V,
    \end{equation*}
    is a bijection, and $d$ and $\widetilde{d}$ represent the same element in $\mathcal{C}(E, A)$, which induces a bijection between $\mathcal{D}(\mathcal{U})/{\equiv}$ and $\mathcal{D}(\mathcal{U}_W)/{\equiv}$.
\end{proposition}
\begin{proof}
    The existence and uniqueness of $h$ follow from Lemma~\ref{lem:graph-linear}.
    Clearly, $j_h$ is a linear isomorphism.
    Moreover, the assignments
    \begin{equation*}
    	d\longmapsto\widetilde d:=(d-h)\circ j_h^{-1},
    	\qquad
    	\widetilde d\longmapsto d:=h+\widetilde d\circ j_h
    \end{equation*}
    are mutually inverse and hence define a bijection $\Hom(V,A)\to\Hom(W,A)$.
    It is independent of the L-dendriform structures.
    The correspondence between
    deformation maps established below is the restriction of this bijection to $\mathcal D(\mathcal{U})$ and $\mathcal D(\mathcal{U}_W)$.
    For all $u \in V$,
    \begin{equation*}
    	(\widetilde{d}(j_h(u)),\;0)+j_h(u)
    	=(d(u)-h(u),\;0)+(h(u),\;u)=(d(u),\;u),
    \end{equation*}
    that is, the graph $G_{\widetilde{d}}$ of $\widetilde{d}$ relative to $A \oplus W$ and the graph of $d$ relative to $A \oplus V$ coincide as subspaces of $E$.
    On the other hand, by Theorem~\ref{thm:universal}, $A\bowtie_{\mathcal{U}}V$ and $A\bowtie_{\mathcal{U}_W}W$ are the same L-dendriform algebra.
    Therefore, $G_{d}$ is an L-dendriform subalgebra of $E=A\bowtie_{\mathcal{U}}V$ if and only if $G_{\widetilde{d}}$ is an L-dendriform subalgebra of $E=A\bowtie_{\mathcal{U}_W}W$,
    which, by Theorem~\ref{thm:graph-complements}, is equivalent to $d\in\mathcal{D}(\mathcal{U})$ and to $\widetilde{d}\in\mathcal{D}(\mathcal{U}_W)$, respectively.
    Thus the map $\mathcal{D}(\mathcal{U}) \to \mathcal{D}(\mathcal{U}_W), d\mapsto\widetilde{d}$ is well-defined and is a bijection satisfying $G_d=G_{\widetilde{d}}$.
    By Theorem~\ref{thm:classifying-complements}, two deformation maps are equivalent under $\equiv$ if and only if their graphs are isomorphic as L-dendriform algebras. Since this bijection preserves the corresponding  L-dendriform subalgebras, it induces a bijection $\mathcal{D}(\mathcal{U})/{\equiv}\to\mathcal{D}(\mathcal{U}_W)/{\equiv}$.
\end{proof}

\begin{corollary}\label{cor:matched-complements}
    Let $\bigl(A,B;\;l_\dr,r_\dr,l_\dl,r_\dl;\;\alpha_\dr,\beta_\dr,\alpha_\dl,\beta_\dl\bigr)$ be a matched pair of L-dendriform algebras, and $A \bowtie_{l_\dr,r_\dr,l_\dl,r_\dl}^{\alpha_\dr,\beta_\dr,\alpha_\dl,\beta_\dl} B$ its associated bicrossed product.
    Then a linear map $d: B \to A$ is a deformation map of the matched pair (viewed as an extending structure of $A$ through $B$) if and only if
    \begin{equation}\label{eq:matched-D}
        \begin{aligned}
            d(u\dr_B v)-d(u)\dr_A d(v)
            &=\alpha_\dr(u)d(v)+\beta_\dr(v)d(u) -d\bigl(l_\dr(d(u))v+r_\dr(d(v))u\bigr), \\
            d(u\dl_B v)-d(u)\dl_A d(v)
            &=\alpha_\dl(u)d(v)+\beta_\dl(v)d(u) -d\bigl(l_\dl(d(u))v+r_\dl(d(v))u\bigr).
        \end{aligned}
    \end{equation}
    In this case, $(B^d, \dr_d, \dl_d)$ is an L-dendriform algebra, where
    \begin{equation}\label{eq:Bd-products}
        \begin{aligned}
            u\dr_d v&=u\dr_B v+l_\dr(d(u))v+r_\dr(d(v))u,\\
            u\dl_d v&=u\dl_B v+l_\dl(d(u))v+r_\dl(d(v))u.
        \end{aligned}
    \end{equation}
    Moreover, every $A$-complement in $A \bowtie_{l_\dr,r_\dr,l_\dl,r_\dl}^{\alpha_\dr,\beta_\dr,\alpha_\dl,\beta_\dl} B$ has the form $B^d$ for a unique such map.
    In particular, the zero map is always a deformation map and $B^0=B$.
\end{corollary}
\begin{proof}
	Note that a matched pair of L-dendriform algebras $\bigl(A,B;\;l_\dr,r_\dr,l_\dl,r_\dl;\;\alpha_\dr,\beta_\dr,\alpha_\dl,\beta_\dl\bigr)$ can be regarded as an extending structure of $A$ through $B$ with $f_\dr=f_\dl=0$, $\diamond_\dr=\dr_B$ and $\diamond_\dl=\dl_B$.
	The conclusion follows from Theorems~\ref{thm:graph-complements} and \ref{thm:classifying-complements}.
\end{proof}

\begin{corollary}\label{cor:O-complements}
    Let $(V; l_\dr,r_\dr,l_\dl,r_\dl)$ be a module of an L-dendriform algebra $A$, and $A \ltimes_{l_\dr,r_\dr,l_\dl,r_\dl} V$ its associated semi-direct product.
    Then a linear map $d:V \to A$ is a deformation map of $(V; l_\dr,r_\dr,l_\dl,r_\dl)$ (viewed as an extending structure of $A$ through $V$) if and only if $d$ is an \textbf{$\mathcal{O}$-operator of $(A, \dr, \dl)$ associated to $(V; l_\dr,r_\dr,l_\dl,r_\dl)$} (see \cite{BLN}), i.e.,
    \begin{equation*}
    	d(u)\dr d(v)=d\bigl(l_\dr(d(u))v+r_\dr(d(v))u\bigr),\qquad
    	d(u)\dl d(v)=d\bigl(l_\dl(d(u))v+r_\dl(d(v))u\bigr),
    \end{equation*}
    for all $u, v \in V$.
    In this case, $(V^d, \dr_d, \dl_d)$ is an L-dendriform algebra, where
    \begin{equation*}
    	u\dr_d v=l_\dr(d(u))v+r_\dr(d(v))u,\qquad
    	u\dl_d v=l_\dl(d(u))v+r_\dl(d(v))u.
    \end{equation*}
    Moreover, every $A$-complement in $A \ltimes_{l_\dr,r_\dr,l_\dl,r_\dl} V$ has the form $V^d$ for a unique $\mathcal{O}$-operator.
\end{corollary}
\begin{proof}
	A module $(V; l_\dr,r_\dr,l_\dl,r_\dl)$ of $A$ can be regarded as a matched pair of L-dendriform algebras with $V$ an abelian L-dendriform algebra and $\alpha_\dr=\beta_\dr=\alpha_\dl=\beta_\dl=0$.
	The conclusion follows from Corollary~\ref{cor:matched-complements}.
\end{proof}

\begin{example}\label{ex:CC-two}
	Let $A=\mathbf{k} e_1$ be the one-dimensional L-dendriform algebra with nonzero product $e_1 \dr_A e_1 = e_1$.
	Let $V=\mathbf{k} e_2$ be a one-dimensional vector space.
	Let $E = A\bowtie_{\mathcal{U}}V$ be the unified product of the extending structure
	\begin{equation*}
		\mathcal{U}(A,V)=\bigl(l_\dr,0,0,0;\;0,0,0,0;\;0,0;\;0,0\bigr),
	\end{equation*}
	where $l_\dr(e_1)e_2=e_2$.
	That is, $E$ is an L-dendriform algebra with basis $\{e_1, e_2\}$ and nonzero products
    \begin{equation*}
    	e_1 \dr_E e_1 = e_1,\qquad e_1 \dr_E e_2 = e_2,
    \end{equation*}
    Every linear map $d_t:V\to A$ is determined by $d_t(e_2) = t e_1$ for a unique $t \in\mathbf{k}$.
    Moreover, every such linear map $d_t$ is a deformation map.
    The associated $A$-complement $(V^{d_t}, \dr_t, \dl_t)$ is given by
    \begin{equation*}
    	e_2 \dr_t e_2 = t e_2,\qquad e_2 \dl_t e_2 = 0.
    \end{equation*}
    To determine all isomorphism classes, let $\sigma:V^{d_t}\to V^{d_s}$ be a linear isomorphism. It has the form $\sigma(e_2)=c e_2$ with $c\ne0$.
    Such $\sigma$ is indeed an isomorphism of L-dendriform algebras if and only if $t=cs$.
    Thus there are exactly two isomorphism classes: the abelian L-dendriform algebra $V^{d_0}$ and the nonabelian L-dendriform algebras $V^{d_t}$ with $t\ne0$.
    Consequently,
    \begin{equation*}
    	[E:A]_{\mathrm{LD}}=2.
    \end{equation*}
\end{example}

\begin{example}\label{ex:CC-empty}
	Let $A=\mathbf{k} a$ be an abelian L-dendriform algebra and $V=\mathbf{k} v$ a vector space.
	Let $E=A\bowtie_{\mathcal{U}}V$ be the unified product of the extending structure
	\begin{equation*}
		\mathcal{U}(A,V)=\bigl(0,0,0,0;\;0,0,0,0;\;f_\dr,f_\dl;\;0,0\bigr),
	\end{equation*}
	where $f_\dr(v,v)=a$ and $f_\dl(v,v)=0$.
	That is, $E$ is an L-dendriform algebra with basis $\{a,v\}$ and nonzero product
    \begin{equation*}
    	v\dr v=a.
    \end{equation*}
    A linear map $d_t:V\to A$ is determined by $d_t(v)=ta$ for a unique $t \in \mathbf{k}$.
    But no value of $t$ makes such a linear map a deformation map.
    Hence, $\mathcal{D}(\mathcal{U})=\varnothing$ and thus $[E:A]_{\mathrm{LD}}=0$.
    Concretely, every vector space complement of $A$ is of the form $\mathbf{k}(ta+v)$, and
    \begin{equation*}
    	(ta+v)\dr(ta+v)=a\notin\mathbf{k}(ta+v).
    \end{equation*}
    Therefore $A$ has no L-dendriform algebra complement.
\end{example}

\begin{example}\label{ex:CC-both}
	Let $A=\mathbf{k} e_1$ be an abelian L-dendriform algebra and $V=\mathbf{k} e_2$ a vector space.
	Let $E=A\bowtie_{\mathcal{U}}V$ be the unified product of the extending structure
	\begin{equation*}
		\mathcal{U}(A,V)=\bigl(0,0,0,0;\;0,0,0,\beta_\dl;\;0,0;\;\diamond_\dr,0\bigr),
	\end{equation*}
	where $e_2\diamond_\dr e_2=e_2$ and $\beta_\dl(e_2)e_1=e_1$.
	That is, $E$ is the two-dimensional L-dendriform algebra of Example~\ref{ex:2dim}, with
	\begin{equation*}
		e_2\dr e_2=e_2,\qquad e_1\dl e_2=e_1.
	\end{equation*}
	A linear map $d_t:V\to A$ is determined by $d_t(e_2)=te_1$ for a unique $t \in \mathbf{k}$.
	Such a linear map is indeed a deformation map if and only if $t = 0$.
	Therefore, the only $A$-complement is $(V, \diamond_\dr, 0)$, and $[E:A]_{\mathrm{LD}}=1$.
\end{example}

%%%%%%%%%%%%%%%%%%%%%%%%%%%%%%%%%%%%%%%%%%%%%%%%%%%%%%%%%%%%%%%%%%%%%%
%%%%%%%%%%%%%%%%%%%%       Crossed products       %%%%%%%%%%%%%%%%%%%%
%%%%%%%%%%%%%%%%%%%%%%%%%%%%%%%%%%%%%%%%%%%%%%%%%%%%%%%%%%%%%%%%%%%%%%
\section{Crossed products and extensions}\label{crossed}

An extension of an L-dendriform algebra is a short exact sequence whose kernel is an ideal.
Unlike the factorizations in Section~\ref{matched}, the roles here are asymmetric: the kernel is an L-dendriform subalgebra, whereas a linear section of the quotient need not be one.
This failure is measured by a crossed system, and the associated crossed product represents every such extension.
When the kernel is abelian, this failure is captured by a $2$-cocycle, and the second cohomology space with coefficients in the induced module classifies the abelian extensions up to equivalence.

\begin{definition}\label{def:precrossed}
	Let $A$ and $V$ be L-dendriform algebras.
	A \textbf{crossed system} of $A$ through $V$ is a system
	\begin{equation*}
		\mathcal{W}(A, V) = (l_\dr,r_\dr,l_\dl,r_\dl,\omega_\dr,\omega_\dl),
	\end{equation*}
	consisting of linear maps $l_\dr, r_\dr, l_\dl, r_\dl: A \to \End(V)$ and bilinear maps $\omega_\dr, \omega_\dl: A \times A \to V$ such that the following conditions hold for all $x,y,z\in A$ and $u,v\in V$:
	\begin{equation}\tag{AC1}\label{AC1}
		\begin{aligned}
			&\omega_\dr(x,y\dr_A z)-\omega_\dr(y,x\dr_A z)
			+l_\dr(x)\omega_\dr(y,z)-l_\dr(y)\omega_\dr(x,z)\\
			&\qquad-\omega_\dr(x\dr_A y,z)-\omega_\dr(x\dl_A y,z)
			+\omega_\dr(y\dr_A x,z)+\omega_\dr(y\dl_A x,z)\\
			&\qquad-r_\dr(z)\omega_\dl(x,y)+r_\dr(z)\omega_\dl(y,x)
			-r_\dr(z)\omega_\dr(x,y)+r_\dr(z)\omega_\dr(y,x)=0,
		\end{aligned}
	\end{equation}
	\begin{equation}\tag{AC2}\label{AC2}
		\begin{aligned}
			&-l_\dl(y)\omega_\dl(x,z)-l_\dl(y)\omega_\dr(x,z)
			+l_\dr(x)\omega_\dl(y,z)\\
			&\qquad+r_\dl(z)\omega_\dl(y,x)-r_\dl(z)\omega_\dr(x,y)
			+\omega_\dl(y\dl_A x,z)-\omega_\dl(x\dr_A y,z)\\
			&\qquad-\omega_\dl(y,x\dl_A z)-\omega_\dl(y,x\dr_A z)
			+\omega_\dr(x,y\dl_A z)=0,
		\end{aligned}
	\end{equation}
	\begin{equation}\tag{X3}\label{X3}
		\begin{aligned}
			&-\omega_\dl(x,y)\dr_V u+\omega_\dl(y,x)\dr_V u
			-\omega_\dr(x,y)\dr_V u+\omega_\dr(y,x)\dr_V u\\
			&\qquad-l_\dr(x\dl_A y)u+l_\dr(y\dl_A x)u-l_\dr(x\dr_A y)u+l_\dr(y\dr_A x)u\\
			&\qquad+l_\dr(x)l_\dr(y)u-l_\dr(y)l_\dr(x)u=0,
		\end{aligned}
	\end{equation}
	\begin{equation}\tag{X4}\label{X4}
		\begin{aligned}
			&-u\dr_V\omega_\dr(x,y)+l_\dr(x)r_\dr(y)u-r_\dr(x\dr_A y)u-r_\dr(y)l_\dl(x)u\\
			&\qquad-r_\dr(y)l_\dr(x)u+r_\dr(y)r_\dl(x)u+r_\dr(y)r_\dr(x)u=0,
		\end{aligned}
	\end{equation}
	\begin{equation}\tag{X5}\label{X5}
		\begin{aligned}
			&-u\dr_V l_\dr(x)v-(l_\dl(x)u)\dr_V v-(l_\dr(x)u)\dr_V v\\
			&\qquad+(r_\dl(x)u)\dr_V v+(r_\dr(x)u)\dr_V v+l_\dr(x)(u\dr_V v)=0,
		\end{aligned}
	\end{equation}
	\begin{equation}\tag{X6}\label{X6}
		\begin{aligned}
			&u\dr_V r_\dr(x)v-v\dr_V r_\dr(x)u-r_\dr(x)(u\dl_V v)+r_\dr(x)(v\dl_V u)\\
			&\qquad-r_\dr(x)(u\dr_V v)+r_\dr(x)(v\dr_V u)=0,
		\end{aligned}
	\end{equation}
	\begin{equation}\tag{X7}\label{X7}
		\begin{aligned}
			&\omega_\dl(y,x)\dl_V u-\omega_\dr(x,y)\dl_V u
			+l_\dl(y\dl_A x)u-l_\dl(x\dr_A y)u\\
			&\qquad-l_\dl(y)l_\dl(x)u-l_\dl(y)l_\dr(x)u+l_\dr(x)l_\dl(y)u=0,
		\end{aligned}
	\end{equation}
	\begin{equation}\tag{X8}\label{X8}
		\begin{aligned}
			&-u\dl_V\omega_\dl(x,y)-u\dl_V\omega_\dr(x,y)+l_\dr(x)r_\dl(y)u\\
			&\qquad-r_\dl(x\dl_A y)u-r_\dl(x\dr_A y)u-r_\dl(y)l_\dr(x)u+r_\dl(y)r_\dl(x)u=0,
		\end{aligned}
	\end{equation}
	\begin{equation}\tag{X9}\label{X9}
		\begin{aligned}
			&u\dr_V\omega_\dl(x,y)-l_\dl(x)r_\dl(y)u-l_\dl(x)r_\dr(y)u +r_\dl(y)l_\dl(x)u-r_\dl(y)r_\dr(x)u+r_\dr(x\dl_A y)u=0,
		\end{aligned}
	\end{equation}
	\begin{equation}\tag{X10}\label{X10}
		\begin{aligned}
			&-u\dl_V l_\dl(x)v-u\dl_V l_\dr(x)v-(l_\dr(x)u)\dl_V v + (r_\dl(x)u)\dl_V v+l_\dr(x)(u\dl_V v)=0,
		\end{aligned}
	\end{equation}
	\begin{equation}\tag{X11}\label{X11}
		\begin{aligned}
			&(l_\dl(x)u)\dl_V v-(r_\dr(x)u)\dl_V v+u\dr_V l_\dl(x)v - l_\dl(x)(u\dl_V v)-l_\dl(x)(u\dr_V v)=0,
		\end{aligned}
	\end{equation}
	\begin{equation}\tag{X12}\label{X12}
		\begin{aligned}
			&-v\dl_V r_\dl(x)u-v\dl_V r_\dr(x)u+u\dr_V r_\dl(x)v + r_\dl(x)(v\dl_V u)-r_\dl(x)(u\dr_V v)=0.
		\end{aligned}
	\end{equation}
\end{definition}

\begin{theorem}\label{thm:crossed}
	Let $(A, \dr_A, \dl_A)$ and $(V, \dr_V, \dl_V)$ be L-dendriform algebras, $l_\dr, r_\dr, l_\dl, r_\dl: A \to \End(V)$ linear maps, and $\omega_\dr, \omega_\dl: A \times A \to V$ bilinear maps.
	Define binary operations $\dr$ and $\dl$ on $A \oplus V$ by
	\begin{equation}\label{crossprod}
		\begin{aligned}
			(x,\;u)\dr(y,\;v)&=\bigl(x\dr_A y,\;\omega_\dr(x,y)+l_\dr(x)v+r_\dr(y)u+u\dr_V v\bigr),\\
			(x,\;u)\dl(y,\;v)&=\bigl(x\dl_A y,\;\omega_\dl(x,y)+l_\dl(x)v+r_\dl(y)u+u\dl_V v\bigr).
		\end{aligned}
	\end{equation}
	Then $(A \oplus V, \dr, \dl)$ is an L-dendriform algebra if and only if
	\begin{equation*}
		\mathcal{W}(A, V) := (l_\dr,r_\dr,l_\dl,r_\dl,\omega_\dr,\omega_\dl)
	\end{equation*}
	is a crossed system of $A$ through $V$.
	In this case, $(A \oplus V, \dr, \dl)$ is called the \textbf{crossed product} of the crossed system $\mathcal{W}(A, V)$, and is denoted by $A \#_{\mathcal{W}} V$.
\end{theorem}
\begin{proof}
	By multilinearity, it suffices to verify \eqref{L1} and \eqref{L2} on triples whose entries lie in $A$ or in $V$.
	On all-$A$ triples, the $A$-components give the defining identities of $(A, \dr_A, \dl_A)$ and the $V$-components give \eqref{AC1}--\eqref{AC2}; on all-$V$ triples the two identities reduce to the defining identities of $(V, \dr_V, \dl_V)$.
	On mixed triples the $A$-components vanish because every product with an entry in $V$ has zero $A$-component, so only the $V$-components require checking. These give \eqref{X3}--\eqref{X12}: the two-$A$-one-$V$ triples yield \eqref{X3}, \eqref{X4} for \eqref{L1} and \eqref{X7}, \eqref{X8}, \eqref{X9} for \eqref{L2}, whereas the one-$A$-two-$V$ triples yield \eqref{X5}, \eqref{X6} for \eqref{L1} and \eqref{X10}, \eqref{X11}, \eqref{X12} for \eqref{L2}.
	Hence, \eqref{L1} and \eqref{L2} are satisfied on all triples if and only if the defining identities of $A$ and $V$ hold together with the conditions \eqref{AC1}--\eqref{AC2} and \eqref{X3}--\eqref{X12}.
\end{proof}

\begin{theorem}\label{thm:GE}
	Let $\pi:E \to A$ be a surjective homomorphism of L-dendriform algebras with $V = \ker\pi$.
	Then there exists a crossed system $\mathcal{W}(A, V) =(l_\dr,r_\dr,l_\dl,r_\dl,\omega_\dr,\omega_\dl)$ of $A$ through $V$ such that
	\begin{equation*}
		A\#_{\mathcal{W}} V \cong E
	\end{equation*}
	as L-dendriform algebras.
	Moreover, the isomorphism $\Phi$ can be chosen so that $\Phi(0,\;v)=v$ and $\pi\Phi(x,\;v)=x$ for all $x\in A$ and $v\in V$.
\end{theorem}
\begin{proof}
	Choose a linear section $s:A\to E$ of $\pi$ such that $\pi s = \id_A$.
	For all $x, y \in A$ and $v \in V$, define linear maps $l_\dr, r_\dr, l_\dl, r_\dl: A \to \End(V)$ and bilinear maps $\omega_\dl, \omega_\dr: A \times A \to V$ by
	\begin{equation*}
		l_\dr(x)v=s(x)\dr_E v,\quad r_\dr(x)v=v\dr_E s(x),\quad
		l_\dl(x)v=s(x)\dl_E v,\quad r_\dl(x)v=v\dl_E s(x),
	\end{equation*}
	and
	\begin{equation*}
		\omega_\dr(x,y)=s(x)\dr_E s(y)-s(x\dr_A y),\qquad
		\omega_\dl(x,y)=s(x)\dl_E s(y)-s(x\dl_A y).
	\end{equation*}
	Since $V=\ker\pi$ is an ideal, $l_\dr(x), r_\dr(x), l_\dl(x), r_\dl(x) \in \End(V)$.
	Since $\pi \omega_\dr(x, y) = \pi \omega_\dl(x, y) = 0$, $\omega_\dr$ and $\omega_\dl$ take values in $V$.
	That is, $l_\dr, r_\dr, l_\dl, r_\dl$ and $\omega_\dl, \omega_\dr$ are well-defined.
	The linear map defined by
	\begin{equation*}
		\Phi:A \oplus V\longrightarrow E,\qquad \Phi(x,\;v)=s(x)+v, \qquad \forall x \in A, v \in V,
	\end{equation*}
	is an isomorphism of vector spaces.
	Define binary operations $\dr$ and $\dl$ on $A \oplus V$ by \eqref{crossprod}.
	For all $x,y\in A$ and $u,v\in V$,
	\begin{align*}
		\Phi\bigl((x,\;u)\dr(y,\;v)\bigr)
		&=s(x\dr_A y)+\omega_\dr(x,y)+l_\dr(x)v+r_\dr(y)u+u\dr_V v\\
		&=s(x)\dr_E s(y)+s(x)\dr_E v+u\dr_E s(y)+u\dr_E v\\
		&=\Phi(x,\;u)\dr_E\Phi(y,\;v),
	\end{align*}
	and similarly $\Phi\bigl((x,\;u)\dl(y,\;v)\bigr) = \Phi(x,\;u)\dl_E\Phi(y,\;v)$.
	Hence, $(A \oplus V, \dr, \dl)$ is an L-dendriform algebra isomorphic to $(E, \dr_E, \dl_E)$ under $\Phi$.
	Theorem~\ref{thm:crossed} then shows that $\mathcal{W} = (l_\dr,r_\dr,l_\dl,r_\dl,\omega_\dr,\omega_\dl)$ is a crossed system of $A$ through $V$.
	Clearly, $\Phi(0,\;v)=v$ and $\pi\Phi(x,\;v)=x$ for all $x\in A$ and $v\in V$.
\end{proof}

\begin{corollary}
	Let $A$ and $V$ be L-dendriform algebras.
	Then $E$ is an \textbf{extension} of $A$ by $V$, i.e.,
	\begin{equation*}
		0\longrightarrow V\longrightarrow E\stackrel{\pi}{\longrightarrow}A\longrightarrow 0,
	\end{equation*}
	is a short exact sequence of L-dendriform algebras such that $V$ is an ideal of $E$, if and only if
	$E \cong A\#_{\mathcal{W}} V$ for some crossed system $\mathcal{W}$ of $A$ through $V$.
\end{corollary}
\begin{proof}
	It follows from Theorem~\ref{thm:crossed} and Theorem~\ref{thm:GE}.
\end{proof}

We now refine the extension in the case where the kernel $V$ is abelian.
In this case, the resulting extension theory is governed by a second cohomology space.
This is the L-dendriform analog of the abelian extensions of anti-dendriform algebras studied in~\cite{SunZeng}.

\begin{definition}\label{def:abext}
	Let $A$ be an L-dendriform algebra and $V$ a vector space.
	An \textbf{abelian extension} of $A$ by $V$ is a short exact sequence of L-dendriform algebras
	\begin{equation*}
		0\longrightarrow V\longrightarrow E\stackrel{\pi}{\longrightarrow}A\longrightarrow 0,
	\end{equation*}
	such that $V$ is an abelian ideal of $E$.
	Two abelian extensions $E$ and $E'$ of $A$ by $V$ are \textbf{equivalent}, denoted by $E \sim_{\mathrm{ext}} E'$, if there is an isomorphism $\varphi:E\to E'$ of L-dendriform algebras such that $\varphi|_V=\id_V$ and $\pi'\varphi=\pi$, where $\pi:E\to A$ and $\pi':E'\to A$ are the projections onto $A$.
\end{definition}

Let $(V; l_\dr,r_\dr,l_\dl,r_\dl)$ be a module of an L-dendriform algebra $(A, \dr_A, \dl_A)$ and let $\omega_\dr,\omega_\dl:A\times A\to V$ be bilinear maps.
Define bilinear operations $\dr$ and $\dl$ on $A\oplus V$ by \eqref{crossprod} with $V$ an abelian L-dendriform algebra, that is
\begin{equation}\label{abprod}
	\begin{aligned}
		(x,\;u)\dr(y,\;v)&=\bigl(x\dr_A y,\;\omega_\dr(x,y)+l_\dr(x)v+r_\dr(y)u\bigr),\\
		(x,\;u)\dl(y,\;v)&=\bigl(x\dl_A y,\;\omega_\dl(x,y)+l_\dl(x)v+r_\dl(y)u\bigr).
	\end{aligned}
\end{equation}
For a pair of bilinear maps $\omega=(\omega_\dr,\omega_\dl)$, we denote by $E_\omega$ the vector space $A\oplus V$ endowed with the operations \eqref{abprod}.
In particular, $E_0$ is the semi-direct product $A\ltimes_{l_\dr,r_\dr,l_\dl,r_\dl}V$.

\begin{remark}
	An abelian extension $0\to V\to E\stackrel{\pi}{\to}A\to0$ is called \textbf{split} if the projection $\pi$ admits a section $s:A\to E$ that is a homomorphism of L-dendriform algebras.
	Every semi-direct product of $A$ by a module on $V$ is a split abelian extension of $A$ by $V$.
	Moreover, by the proof of Theorem~\ref{thm:GE}, every split abelian extension of $A$ by $V$ is equivalent to the semi-direct product $E_0 = A\ltimes_{l_\dr,r_\dr,l_\dl,r_\dl}V$ for some module $(V; l_\dr,r_\dr,l_\dl,r_\dl)$.
\end{remark}

\begin{definition}\label{def:cocycle}
	Let $A$ be an L-dendriform algebra and $(V; l_\dr,r_\dr,l_\dl,r_\dl)$ a module of $A$.
	A \textbf{$2$-cocycle of $A$ with coefficients in $V$} is a pair of bilinear maps $(\omega_\dr,\omega_\dl): A \times A\to V$ satisfying \eqref{AC1}--\eqref{AC2},
	i.e., $(l_\dr,r_\dr,l_\dl,r_\dl,\omega_\dr,\omega_\dl)$ is a crossed system of $A$ through the abelian L-dendriform algebra $V$.
	The vector space of such $2$-cocycles is denoted by $Z^2(A,V)$.
\end{definition}

\begin{corollary}\label{coro:abext}
	Let $A$ be an L-dendriform algebra and $(V; l_\dr,r_\dr,l_\dl,r_\dl)$ a module of $A$, and $\omega_\dr,\omega_\dl:A\times A\to V$ bilinear maps.
	Then $E_\omega$ is an L-dendriform algebra if and only if $\omega = (\omega_\dr,\omega_\dl) \in Z^2(A,V)$.
	In this case, $E_\omega$ is an abelian extension of $A$ by $V$.
\end{corollary}
\begin{proof}
	 It can be directly obtained from  Theorem~\ref{thm:crossed}.
\end{proof}

\begin{proposition}\label{prop:coboundary}
	Let $A$ be an L-dendriform algebra and $(V; l_\dr,r_\dr,l_\dl,r_\dl)$ a module of $A$.
	Let $f: A \to V$ be a linear map, and for all $x, y \in A$, define $\delta_\dr f,\; \delta_\dl f: A \times A \to V$ by
	\begin{equation}\label{delta}
		\begin{aligned}
			\delta_\dr f(x,y)&=f(x\dr_A y)-l_\dr(x)f(y)-r_\dr(y)f(x), \\
			\delta_\dl f(x,y)&=f(x\dl_A y)-l_\dl(x)f(y)-r_\dl(y)f(x).
		\end{aligned}
	\end{equation}
	Then $\delta f = (\delta_\dr f,\; \delta_\dl f) \in Z^2(A, V)$.
\end{proposition}
\begin{proof}
	Define a linear map $\Phi: E_0 \to E_{\delta f}$ by
	\begin{equation*}
		\Phi(x,\;u)=\bigl(x,\;u + f(x)\bigr), \qquad \forall x \in A, u \in V.
	\end{equation*}
	Clearly, $\Phi$ is an isomorphism of vector spaces.
	For all $x, y \in A$ and $u, v \in V$, we have
	\begin{align*}
		\Phi\bigl((x,\; u)\dr(y,\; v)\bigr)
		&=\bigl(x\dr_A y,\; l_\dr(x)v+r_\dr(y)u+f(x\dr_A y)\bigr) \\
		&=\bigl(x\dr_A y,\; l_\dr(x)v+r_\dr(y)u+\delta_\dr f(x,y) + l_\dr(x)f(y)+r_\dr(y)f(x)\bigr) \\
		&= (x,\; u + f(x)) \dr (y,\; v + f(y)) = \Phi(x,\; u) \dr \Phi(y,\; v),
	\end{align*}
	and similarly
	\begin{equation*}
		\Phi\bigl((x,\; u)\dl(y,\; v)\bigr) = \Phi(x,\; u) \dl \Phi(y,\; v).
	\end{equation*}
	Hence $E_{\delta f}$ is L-dendriform and $\Phi$
	is an isomorphism of L-dendriform algebras.
	Corollary~\ref{coro:abext} shows that $\delta f\in Z^2(A,V)$.
\end{proof}

\begin{definition}\label{def:coboundary}
	Let $A$ be an L-dendriform algebra and $(V; l_\dr,r_\dr,l_\dl,r_\dl)$ a module of $A$.
	We denote by $B^2(A,V)=\{\delta f\mid f\in\Hom(A,V)\}$ the space of \textbf{coboundaries} and by
	\[
	H^2(A,V)=Z^2(A,V)/B^2(A,V)
	\]
	the \textbf{second cohomology space} of $A$ with coefficients in $V$.
	By Proposition~\ref{prop:coboundary}, $B^2(A,V)\subseteq Z^2(A,V)$ and $H^2(A,V)$ is well-defined.
\end{definition}

\begin{lemma}\label{lem:induced-module}
	Let $A$ be an L-dendriform algebra, $V$ a vector space, and $0\to V\to E\stackrel{\pi}{\to}A\to0$ an
	abelian extension of $A$ by $V$.
	Choose a linear section $s:A\to E$ of $\pi$,
	and for all $x,y\in A$ and $v\in V$,
	define linear maps $l_\dr, r_\dr, l_\dl, r_\dl: A \to \End(V)$ and bilinear maps $\omega_\dl, \omega_\dr: A \times A \to V$ by
	\begin{equation}\label{eq:induced}
		l_\dr(x)v=s(x)\dr_E v,\quad r_\dr(x)v=v\dr_E s(x),\quad
		l_\dl(x)v=s(x)\dl_E v,\quad r_\dl(x)v=v\dl_E s(x),
	\end{equation}
	and
	\begin{equation}\label{eq:inducedscs}
		\omega_\dr(x,y)=s(x)\dr_E s(y)-s(x\dr_A y),\qquad
		\omega_\dl(x,y)=s(x)\dl_E s(y)-s(x\dl_A y).
	\end{equation}
	Then the following statements hold.
	\begin{enumerate}[label=(\roman*)]
		\item $(V;l_\dr,r_\dr,l_\dl,r_\dl)$ is a module of $A$, which is independent of the choice of $s$ and
		called the \textbf{induced module} of the abelian extension.
		
		\item $\omega=(\omega_\dr,\omega_\dl)\in Z^2(A,V)$, and the linear map
		\begin{equation*}
			\Phi:E_\omega\longrightarrow E,\qquad \Phi(x,\;u)=s(x)+u,\qquad \forall x\in A,\ u\in V,
		\end{equation*}
		is an isomorphism of L-dendriform algebras with $\Phi(0,\;u)=u$ and $\pi\Phi(x,\;u)=x$.
		Thus, $E \sim_{\mathrm{ext}} E_\omega$ as abelian extensions of $A$ by $V$.
		
		\item If $s'=s+f$ is another linear section of $\pi$ with $f:A\to V$ linear, and $\omega'$ denotes
		the pair associated with $s'$ by \eqref{eq:inducedscs},
		then $\omega'_\star=\omega_\star-\delta_\star f$
		for $\star\in\{\dr,\dl\}$.
		In particular, $[\omega]\in H^2(A,V)$ is independent of the choice of $s$.
	\end{enumerate}
\end{lemma}
\begin{proof}
	\emph{(i).}
	By Theorem~\ref{thm:GE}, $\mathcal{W}(A, V) =(l_\dr,r_\dr,l_\dl,r_\dl,\omega_\dr,\omega_\dl)$ is a crossed system of $A$ through $V$.
	Since $V$ is abelian, the conditions \eqref{X5}, \eqref{X6} and \eqref{X10}--\eqref{X12} are vacuous, while \eqref{X3}, \eqref{X4}, \eqref{X7}, \eqref{X8} and \eqref{X9} reduce respectively to \eqref{M1}, \eqref{M3}, \eqref{M2}, \eqref{M5} and \eqref{M4}.
	That is, $(V;l_\dr,r_\dr,l_\dl,r_\dl)$ is a module of $A$.
	For the independence, let $s'=s+f$ be another linear section. Since $f(x)\in V$ and $V$ is abelian,
	$f(x)\star_E v=v\star_E f(x)=0$, and therefore
	\begin{equation*}
		l'_\star(x)v=s'(x)\star_E v=(s(x)+f(x))\star_E v=s(x)\star_E v=l_\star(x)v,
	\end{equation*}
	and similarly $r'_\star=r_\star$, where $\star \in \{\dr, \dl\}$.

	\emph{(ii).}
	For all $x,y\in A$ and $u,v\in V$, by \eqref{abprod},
	\begin{align*}
		\Phi\bigl((x,\;u)\dr(y,\;v)\bigr)
		&=s(x\dr_A y)+\omega_\dr(x,y)+l_\dr(x)v+r_\dr(y)u\\
		&=s(x)\dr_E s(y)+s(x)\dr_E v+u\dr_E s(y)\\
		&=\bigl(s(x)+u\bigr)\dr_E\bigl(s(y)+v\bigr)=\Phi(x,\;u)\dr_E\Phi(y,\;v),
	\end{align*}
	and similarly for $\dl$.
	Since $\Phi$ is a linear isomorphism with inverse
	$w\mapsto\bigl(\pi(w),\;w-s(\pi(w))\bigr)$,
	$E_\omega$ is an L-dendriform algebra isomorphic to $E$.
	Corollary~\ref{coro:abext} then yields $\omega\in Z^2(A,V)$.
	By construction $\Phi(0,\;u)=u$ and $\pi\Phi(x,\;u)=x$,
	that is, $E_\omega \sim_{\mathrm{ext}} E$ as abelian extensions of $A$ by $V$.

	\emph{(iii).}
	For $\star\in\{\dr,\dl\}$ and $x,y\in A$,
	\begin{align*}
		\omega'_\star(x,y)
		&=s'(x)\star_E s'(y)-s'(x\star_A y)\\
		&=\omega_\star(x,y)+s(x)\star_E f(y)+f(x)\star_E s(y)-f(x\star_A y)\\
		&=\omega_\star(x,y)+l_\star(x)f(y)+r_\star(y)f(x)-f(x\star_A y)
		=\omega_\star(x,y)-\delta_\star f(x,y).
	\end{align*}
	Hence $\omega'-\omega=-\delta f
	\in B^2(A,V)$ and $[\omega']=[\omega]$ in $H^2(A,V)$.
\end{proof}

\begin{theorem}\label{thm:H2}
	Let $A$ be an L-dendriform algebra and $(V; l_\dr,r_\dr,l_\dl,r_\dl)$ a module of $A$.
	Then there is a bijection between $H^2(A,V)$ and the set of equivalence classes of abelian extensions of $A$ by $V$ whose induced module structure is the given one.
\end{theorem}
\begin{proof}
	\emph{Well-defined.}
	A $2$-cocycle $\omega\in Z^2(A,V)$ defines the abelian extension $E_\omega$ by Corollary~\ref{coro:abext}.
	If $\omega'=\omega+\delta f$ with $f: A \to V$ linear, then a direct computation shows that the map $\Theta:E_\omega\to E_{\omega'}$, $\Theta(x,\;v)=(x,\;v+f(x))$ is an isomorphism of L-dendriform algebras.
	Moreover, $\Theta(0,\; v) = (0,\; v)$ and $\pi' \Theta(x,\; v) = \pi'(x,\; v+f(x)) = x$.
	That is, $E_\omega$ and $E_{\omega'}$ are equivalent abelian extensions.

	\emph{Surjective.}
	Let $0\to V\to E\stackrel{\pi}{\to}A\to0$ be an abelian extension whose induced module
	structure is $(V; l_\dr,r_\dr,l_\dl,r_\dl)$. By Lemma~\ref{lem:induced-module}(ii) there is
	$\omega\in Z^2(A,V)$ such that $E \sim_{\mathrm{ext}} E_\omega$ as abelian extensions of $A$ by $V$.
	Hence $E$ is the image of the class $[\omega]$.

	\emph{Injective.} Suppose that $\Theta:E_\omega\to E_{\omega'}$ is an equivalence of abelian extensions.
	The conditions $\Theta(0,\;v)=(0,\;v)$ and $\pi'\Theta(x,\;0)=x$ yield
	\begin{equation*}
		\Theta(x,\;u)=\Theta(x,\;0)+\Theta(0,\;u)=(x,\; f(x)) + (0,\;u) = (x,\; u + f(x)),
	\end{equation*}
	for a linear map $f: A \to V$.
	Comparing the $V$-components of the equality $\Theta\bigl((x,\;0)\star(y,\;0)\bigr)=\Theta(x,\;0)\star'\Theta(y,\;0)$ gives
	\begin{equation*}
		\omega_\star(x,y)+f(x\star_A y)=\omega'_\star(x,y)+l_\star(x)f(y)+r_\star(y)f(x),
	\end{equation*}
	i.e., $\omega'-\omega=\delta f$.
	Therefore, $\omega'$ and $\omega$ represent the same class in $H^2(A,V)$.
\end{proof}

\begin{example}\label{ex:hdfdi}
	Let $(A, \dr, \dl)$ be the two-dimensional L-dendriform algebra of Example~\ref{ex:2dim}, with basis $\{e_1,e_2\}$ and nonzero products
	\begin{equation*}
		e_2\dr e_2=e_2,\qquad e_1\dl e_2=e_1,
	\end{equation*}
	and let $(V=\mathbf{k}v_0; 0,0,0,0)$ be the trivial module of $A$.
	Since $V$ is one-dimensional, a pair $(\omega_\dr,\;\omega_\dl)$ of bilinear maps $A\times A\to V$ is determined by the eight coefficients $\omega_\dr(e_i,e_j)$ and $\omega_\dl(e_i,e_j)$, $i,j\in\{1,2\}$. For the trivial module, the cocycle conditions \eqref{AC1}--\eqref{AC2} reduce to
	\begin{equation*}
		\begin{aligned}
			\omega_\dr(x,y\dr z)-\omega_\dr(y,x\dr z)
			&-\omega_\dr(x\dr y,z)-\omega_\dr(x\dl y,z)
			+\omega_\dr(y\dr x,z)+\omega_\dr(y\dl x,z)=0,\\
			\omega_\dl(y\dl x,z)-\omega_\dl(x\dr y,z)
			&-\omega_\dl(y,x\dl z)-\omega_\dl(y,x\dr z)
			+\omega_\dr(x,y\dl z)=0.
		\end{aligned}
	\end{equation*}
	Substituting basis elements for $x, y, z$, these equations leave exactly the three coefficients
	\begin{equation*}
		\omega_\dr(e_1,e_2),\qquad \omega_\dr(e_2,e_2),\qquad \omega_\dl(e_1,e_2),
	\end{equation*}
	free and force the remaining five to vanish:
	\begin{equation*}
		\omega_\dr(e_1,e_1)=\omega_\dr(e_2,e_1)=\omega_\dl(e_1,e_1)=\omega_\dl(e_2,e_1)=\omega_\dl(e_2,e_2)=0.
	\end{equation*}
	Thus, $Z^2(A,V)$ is three-dimensional, spanned by the cocycles having a single nonzero coefficient $v_0$ at $\omega_\dr(e_1,e_2)$, $\omega_\dr(e_2,e_2)$ and $\omega_\dl(e_1,e_2)$, respectively.

	For the coboundaries, define
	\begin{equation*}
		\lambda_i:A\to V, \qquad \lambda_i(e_j)=\delta_{ij}v_0, \qquad i, j \in \{1, 2\}.
	\end{equation*}
	For the trivial module, \eqref{delta} reduces to $\delta_\dr f(x,y)=f(x\dr y)$ and $\delta_\dl f(x,y)=f(x\dl y)$.
	Hence, $\delta\lambda_2$ has a single nonzero value $(\delta_\dr\lambda_2)(e_2,e_2)=v_0$, and $\delta\lambda_1$ has a single nonzero value $(\delta_\dl\lambda_1)(e_1,e_2)=v_0$.
	Therefore $B^2(A,V)$ is two-dimensional, spanned by $\delta\lambda_1$ and $\delta\lambda_2$, and
	\begin{equation*}
		\dim H^2(A,V)=\dim Z^2(A,V)-\dim B^2(A,V)=3-2=1.
	\end{equation*}
	
	Now take the cocycle $\omega$ with $\omega_\dr(e_1,e_2)=v_0$ and all other coefficients zero.
	Then $E_\omega$ is an L-dendriform algebra with basis $\{e_1,e_2,v_0\}$ and nonzero products
	\begin{equation*}
		e_2\dr e_2=e_2,\qquad e_1\dr e_2=v_0,\qquad e_1\dl e_2=e_1,
	\end{equation*}
	which is an abelian extension of $A$ by $V$.
	Since $\omega$ cannot be written as a linear combination of $\delta\lambda_1$ and $\delta\lambda_2$, the class $[\omega]$ in $H^2(A,V)$ is nonzero, and by Theorem~\ref{thm:H2} the extension $E_\omega$ is not equivalent to the split abelian extension $E_0$.
	In fact, the two L-dendriform algebras are not even isomorphic: the span of all $\dr$-products is two-dimensional in $E_\omega$ (namely $\mathbf{k}e_2+\mathbf{k}v_0$), while it is one-dimensional in the split abelian extension $E_0$ (namely $\mathbf{k}e_2$).
\end{example}

%%%%%%%%%%%%%%%%%%%%%%%%%%%%%%%%%%%%%%%%%%%%%%%%%%%%%%%%%%%%%%%%%%%%%%
%%%%%%%%%%%%%%%%%%%%           Appendix           %%%%%%%%%%%%%%%%%%%%
%%%%%%%%%%%%%%%%%%%%%%%%%%%%%%%%%%%%%%%%%%%%%%%%%%%%%%%%%%%%%%%%%%%%%%
\appendix

\section{Verification of the compatibility conditions}\label{app}

In this appendix, we prove Theorem~\ref{main}.
By multilinearity, it suffices to verify \eqref{L1} and \eqref{L2} on triples whose entries lie in $A$ or in $B$.
Such triples fall into four types: all entries in $A$, all entries in $B$, two entries in $A$ and one in $B$, and one entry in $A$ and two in $B$.

For triples with all entries in $A$ (resp. $B$), the cross terms in \eqref{prod} vanish, and the two identities reduce to the defining identities of $A$ (resp. $B$).

It remains to verify the twelve mixed cases---the three permutations of the pattern $(A, A, B)$, and the three permutations of the pattern $(A, B, B)$, for each of \eqref{L1} and \eqref{L2}.
In each mixed case, the expression splits into an $A$-component and a $B$-component, both of which must vanish.

\begin{lemma}\label{lem:mixed}
    Let $x,y\in A$ and $u,v\in B$.
    The mixed components of identities \eqref{L1} and \eqref{L2} are listed in Table~\ref{tab:cases}.
    Thus, all mixed components vanish if and only if the compatibility conditions \eqref{C1}--\eqref{C10} and the module equations \eqref{M1}--\eqref{M5} and \eqref{M1}$'$--\eqref{M5}$'$ hold.
    Here the primed equations \eqref{M1}$'$--\eqref{M5}$'$ are the module equations for the actions of $B$ on $A$, obtained from \eqref{M1}--\eqref{M5} by replacing $x,y$ with $u,v$ and each action of $A$ on $B$ with the corresponding action of $B$ on $A$.
\end{lemma}
\begin{table}[ht]
    \centering
    \caption{The mixed cases.}\label{tab:cases}
    \begin{tabular}{c|c|c}
        Identity & $A$-component & $B$-component\\\hline
        \eqref{L1}, $(x,\;y,\;u)$ & \eqref{C1} & \eqref{M1}\\
        \eqref{L1}, $(x,\;u,\;y)$ & \eqref{C2} & $-\eqref{M3}$\\
        \eqref{L1}, $(u,\;x,\;y)$ & $-\eqref{C2}$ & \eqref{M3}\\\hline
        \eqref{L2}, $(x,\;y,\;u)$ & \eqref{C3} & \eqref{M2}\\
        \eqref{L2}, $(x,\;u,\;y)$ & \eqref{C4} & \eqref{M5}\\
        \eqref{L2}, $(u,\;x,\;y)$ & \eqref{C5} & \eqref{M4}\\\hline
        \eqref{L1}, $(x,\;u,\;v)$ & \eqref{M3}$'$ & \eqref{C6}\\
        \eqref{L1}, $(u,\;x,\;v)$ & $-\eqref{M3}'$ & $-\eqref{C6}$\\
        \eqref{L1}, $(u,\;v,\;x)$ & \eqref{M1}$'$ & \eqref{C7}\\\hline
        \eqref{L2}, $(x,\;u,\;v)$ & \eqref{M4}$'$ & \eqref{C8}\\
        \eqref{L2}, $(u,\;x,\;v)$ & \eqref{M5}$'$ & \eqref{C10}\\
        \eqref{L2}, $(u,\;v,\;x)$ & \eqref{M2}$'$ & \eqref{C9}
    \end{tabular}
\end{table}
\begin{proof}[Proof of Lemma~\ref{lem:mixed}]
    We illustrate the component expansion by treating four representative cases: two for \eqref{L1} and two for \eqref{L2}.
    The remaining eight cases are verified in the same way.

    \emph{Case \eqref{L1}, $(x,\;y,\;u)$.}
    For $x,y\in A$ and $u\in B$, \eqref{prod} gives
    \begin{align*}
    	(x,\;0)\dr\bigl((y,\;0)\dr(0,\;u)\bigr)
    	&=\bigl(x\dr_A\beta_\dr(u)y+\beta_\dr(l_\dr(y)u)x,\; l_\dr(x)l_\dr(y)u\bigr), \\
    	\bigl((x,\;0)\dr(y,\;0)\bigr)\dr(0,\;u)&=\bigl(\beta_\dr(u)(x\dr_A y),\;l_\dr(x\dr_A y)u\bigr), \\
    	\bigl((x,\;0)\dl(y,\;0)\bigr)\dr(0,\;u)&=\bigl(\beta_\dr(u)(x\dl_A y),\;l_\dr(x\dl_A y)u\bigr), \\
    	(y,\;0)\dr\bigl((x,\;0)\dr(0,\;u)\bigr)
    	&=\bigl(y\dr_A\beta_\dr(u)x+\beta_\dr(l_\dr(x)u)y,\; l_\dr(y)l_\dr(x)u\bigr), \\
    	\bigl((y,\;0)\dl(x,\;0)\bigr)\dr(0,\;u)&=\bigl(\beta_\dr(u)(y\dl_A x),\;l_\dr(y\dl_A x)u\bigr), \\
    	\bigl((y,\;0)\dr(x,\;0)\bigr)\dr(0,\;u)&=\bigl(\beta_\dr(u)(y\dr_A x),\;l_\dr(y\dr_A x)u\bigr).
    \end{align*}
    Substituting these expressions into \eqref{L1} and collecting the $A$- and $B$-components, we obtain \eqref{C1} and \eqref{M1}, respectively.

    \emph{Case \eqref{L1}, $(x,\;u,\;v)$.} For $x\in A$ and $u,v\in B$, we have
    \begin{align*}
    	(x,\;0)\dr\bigl((0,\;u)\dr(0,\;v)\bigr)&=\bigl(\beta_\dr(u\dr_B v)x,\; l_\dr(x)(u\dr_B v)\bigr), \\
    	\bigl((x,\;0)\dr(0,\;u)\bigr)\dr(0,\;v)
    	&=\bigl(\beta_\dr(v)\beta_\dr(u)x,\;(l_\dr(x)u)\dr_B v+l_\dr(\beta_\dr(u)x)v\bigr), \\
    	\bigl((x,\;0)\dl(0,\;u)\bigr)\dr(0,\;v)
    	&=\bigl(\beta_\dr(v)\beta_\dl(u)x,\;(l_\dl(x)u)\dr_B v+l_\dr(\beta_\dl(u)x)v\bigr), \\
    	(0,\;u)\dr\bigl((x,\;0)\dr(0,\;v)\bigr)
    	&=\bigl(\alpha_\dr(u)\beta_\dr(v)x,\;u\dr_B(l_\dr(x)v)+r_\dr(\beta_\dr(v)x)u\bigr), \\
    	\bigl((0,\;u)\dl(x,\;0)\bigr)\dr(0,\;v)
    	&=\bigl(\beta_\dr(v)\alpha_\dl(u)x,\;(r_\dl(x)u)\dr_B v+l_\dr(\alpha_\dl(u)x)v\bigr), \\
    	\bigl((0,\;u)\dr(x,\;0)\bigr)\dr(0,\;v)
    	&=\bigl(\beta_\dr(v)\alpha_\dr(u)x,\;(r_\dr(x)u)\dr_B v+l_\dr(\alpha_\dr(u)x)v\bigr).
    \end{align*}
    Collecting the $A$- and $B$-components, we obtain \eqref{M3}$'$ and \eqref{C6}, respectively.

    \emph{Case \eqref{L2}, $(u,\;x,\;y)$.} For $u\in B$ and $x,y\in A$, the products appearing in \eqref{L2} have the following $A$-components:
    \begin{align*}
    	(0,\;u)\dr\bigl((x,\;0)\dl(y,\;0)\bigr)&=\bigl(\alpha_\dr(u)(x\dl y),\;\cdots\bigr), \\
    	\bigl((0,\;u)\dr(x,\;0)\bigr)\dl(y,\;0)
    	&=\bigl((\alpha_\dr(u)x)\dl y+\alpha_\dl(r_\dr(x)u)y,\;\cdots\bigr), \\
    	(x,\;0)\dl\bigl((0,\;u)\dr(y,\;0)\bigr)
    	&=\bigl(x\dl(\alpha_\dr(u)y)+\beta_\dl(r_\dr(y)u)x,\;\cdots\bigr), \\
    	(x,\;0)\dl\bigl((0,\;u)\dl(y,\;0)\bigr)
    	&=\bigl(x\dl(\alpha_\dl(u)y)+\beta_\dl(r_\dl(y)u)x,\;\cdots\bigr), \\
    	\bigl((x,\;0)\dl(0,\;u)\bigr)\dl(y,\;0)
    	&=\bigl((\beta_\dl(u)x)\dl y+\alpha_\dl(l_\dl(x)u)y,\;\cdots\bigr).
    \end{align*}
    Collecting the $A$-components yields \eqref{C5}.

    \emph{Case \eqref{L2}, $(u,\;x,\;v)$.} For $u,v\in B$ and $x\in A$, the products appearing in \eqref{L2} have the following $B$-components:
    \begin{align*}
        (0,\;u)\dr\bigl((x,\;0)\dl(0,\;v)\bigr)&=\bigl(\cdots,\;u\dr_B(l_\dl(x)v)+r_\dr(\beta_\dl(v)x)u\bigr),\\
        \bigl((0,\;u)\dr(x,\;0)\bigr)\dl(0,\;v)&=\bigl(\cdots,\;(r_\dr(x)u)\dl_B v+l_\dl(\alpha_\dr(u)x)v\bigr),\\
        (x,\;0)\dl\bigl((0,\;u)\dr(0,\;v)\bigr)&=\bigl(\cdots,\;l_\dl(x)(u\dr_B v)\bigr),\\
        (x,\;0)\dl\bigl((0,\;u)\dl(0,\;v)\bigr)&=\bigl(\cdots,\;l_\dl(x)(u\dl_B v)\bigr),\\
        \bigl((x,\;0)\dl(0,\;u)\bigr)\dl(0,\;v)&=\bigl(\cdots,\;(l_\dl(x)u)\dl_B v+l_\dl(\beta_\dl(u)x)v\bigr).
	\end{align*}
    Collecting the $B$-components yields \eqref{C10}.
\end{proof}

\begin{proof}[Proof of Theorem~\ref{main}]
    The two identities \eqref{L1} and \eqref{L2} hold on
    $A \oplus B$ if and only if they hold on triples whose entries lie in $A$ or $B$.
    By Lemma~\ref{lem:mixed}, this is equivalent to requiring that $(A,\dr_A,\dl_A)$ and
    $(B,\dr_B,\dl_B)$ are L-dendriform algebras and that \eqref{C1}--\eqref{C10}, \eqref{M1}--\eqref{M5},
    \eqref{M1}$'$--\eqref{M5}$'$ hold.
    This is precisely the definition of a matched pair of
    L-dendriform algebras (Definition~\ref{def:matched}).
\end{proof}

\begin{remark}
    The component calculations clarify the respective roles of the two families of conditions. The ten mixed compatibility equations \eqref{C1}--\eqref{C10} arise from the $A$-components of triples with two entries in $A$ and one in $B$, and from the $B$-components of triples with one entry in $A$ and two in $B$; the complementary components, namely the $B$-components of the former and the $A$-components of the latter, yield the module equations, as summarized in Table~\ref{tab:cases}.
\end{remark}

\section{The conditions for a unified product}\label{app:unified}

In this appendix, we list the conditions \eqref{U1}--\eqref{U14} of Proposition~\ref{prop:unified}. Throughout, $x,y,z\in A$ and $u,v,w\in V$.

\begin{equation}\tag{U1}\label{U1}
    \begin{aligned}
        &\big(x\triangleright f_\triangleright(u,v)\big)-\alpha_\triangleright(u)\beta_\triangleright(v)x+\beta_\triangleright(v)\alpha_\triangleleft(u)x\\
        &\qquad+\beta_\triangleright(v)\alpha_\triangleright(u)x-\beta_\triangleright(v)\beta_\triangleleft(u)x-\beta_\triangleright(v)\beta_\triangleright(u)x\\
        &\qquad+\beta_\triangleright(\big(u\diamond_\triangleright v\big))x-f_\triangleright(u,l_\triangleright(x)v)-f_\triangleright(l_\triangleleft(x)u,v)\\
        &\qquad-f_\triangleright(l_\triangleright(x)u,v)+f_\triangleright(r_\triangleleft(x)u,v)+f_\triangleright(r_\triangleright(x)u,v)=0,
    \end{aligned}
\end{equation}
\begin{equation}\tag{U2}\label{U2}
    \begin{aligned}
        &-\big(u\diamond_\triangleright l_\triangleright(x)v\big)-\big(l_\triangleleft(x)u\diamond_\triangleright v\big)-\big(l_\triangleright(x)u\diamond_\triangleright v\big)\\
        &\qquad+\big(r_\triangleleft(x)u\diamond_\triangleright v\big)+\big(r_\triangleright(x)u\diamond_\triangleright v\big)+l_\triangleright(\alpha_\triangleleft(u)x)v\\
        &\qquad+l_\triangleright(\alpha_\triangleright(u)x)v-l_\triangleright(\beta_\triangleleft(u)x)v-l_\triangleright(\beta_\triangleright(u)x)v\\
        &\qquad+l_\triangleright(x)\big(u\diamond_\triangleright v\big)-r_\triangleright(\beta_\triangleright(v)x)u=0,
    \end{aligned}
\end{equation}
\begin{equation}\tag{U3}\label{U3}
    \begin{aligned}
        &-\big(f_\triangleleft(u,v)\triangleright x\big)+\big(f_\triangleleft(v,u)\triangleright x\big)-\big(f_\triangleright(u,v)\triangleright x\big)\\
        &\qquad+\big(f_\triangleright(v,u)\triangleright x\big)+\alpha_\triangleright(u)\alpha_\triangleright(v)x-\alpha_\triangleright(v)\alpha_\triangleright(u)x\\
        &\qquad-\alpha_\triangleright(\big(u\diamond_\triangleleft v\big))x+\alpha_\triangleright(\big(v\diamond_\triangleleft u\big))x-\alpha_\triangleright(\big(u\diamond_\triangleright v\big))x\\
        &\qquad+\alpha_\triangleright(\big(v\diamond_\triangleright u\big))x+f_\triangleright(u,r_\triangleright(x)v)-f_\triangleright(v,r_\triangleright(x)u)=0,
    \end{aligned}
\end{equation}
\begin{equation}\tag{U4}\label{U4}
    \begin{aligned}
        &\big(u\diamond_\triangleright r_\triangleright(x)v\big)-\big(v\diamond_\triangleright r_\triangleright(x)u\big)-r_\triangleright(\alpha_\triangleright(u)x)v\\
        &\qquad+r_\triangleright(\alpha_\triangleright(v)x)u-r_\triangleright(x)\big(u\diamond_\triangleleft v\big)+r_\triangleright(x)\big(v\diamond_\triangleleft u\big)\\
        &\qquad-r_\triangleright(x)\big(u\diamond_\triangleright v\big)+r_\triangleright(x)\big(v\diamond_\triangleright u\big)=0,
    \end{aligned}
\end{equation}
\begin{equation}\tag{U5}\label{U5}
    \begin{aligned}
        &\big(x\triangleright f_\triangleleft(u,v)\big)-\alpha_\triangleleft(u)\beta_\triangleleft(v)x-\alpha_\triangleleft(u)\beta_\triangleright(v)x\\
        &\qquad+\beta_\triangleleft(v)\alpha_\triangleleft(u)x-\beta_\triangleleft(v)\beta_\triangleright(u)x+\beta_\triangleright(\big(u\diamond_\triangleleft v\big))x\\
        &\qquad-f_\triangleleft(u,l_\triangleleft(x)v)-f_\triangleleft(u,l_\triangleright(x)v)-f_\triangleleft(l_\triangleright(x)u,v)\\
        &\qquad+f_\triangleleft(r_\triangleleft(x)u,v)=0,
    \end{aligned}
\end{equation}
\begin{equation}\tag{U6}\label{U6}
    \begin{aligned}
        &-\big(u\diamond_\triangleleft l_\triangleleft(x)v\big)-\big(u\diamond_\triangleleft l_\triangleright(x)v\big)-\big(l_\triangleright(x)u\diamond_\triangleleft v\big)\\
        &\qquad+\big(r_\triangleleft(x)u\diamond_\triangleleft v\big)+l_\triangleleft(\alpha_\triangleleft(u)x)v-l_\triangleleft(\beta_\triangleright(u)x)v\\
        &\qquad+l_\triangleright(x)\big(u\diamond_\triangleleft v\big)-r_\triangleleft(\beta_\triangleleft(v)x)u-r_\triangleleft(\beta_\triangleright(v)x)u=0,
    \end{aligned}
\end{equation}
\begin{equation}\tag{U7}\label{U7}
    \begin{aligned}
        &-\big(x\triangleleft f_\triangleleft(u,v)\big)-\big(x\triangleleft f_\triangleright(u,v)\big)+\alpha_\triangleright(u)\beta_\triangleleft(v)x\\
        &\qquad-\beta_\triangleleft(v)\alpha_\triangleright(u)x+\beta_\triangleleft(v)\beta_\triangleleft(u)x-\beta_\triangleleft(\big(u\diamond_\triangleleft v\big))x\\
        &\qquad-\beta_\triangleleft(\big(u\diamond_\triangleright v\big))x+f_\triangleleft(l_\triangleleft(x)u,v)-f_\triangleleft(r_\triangleright(x)u,v)\\
        &\qquad+f_\triangleright(u,l_\triangleleft(x)v)=0,
    \end{aligned}
\end{equation}
\begin{equation}\tag{U8}\label{U8}
    \begin{aligned}
        &\big(l_\triangleleft(x)u\diamond_\triangleleft v\big)-\big(r_\triangleright(x)u\diamond_\triangleleft v\big)+\big(u\diamond_\triangleright l_\triangleleft(x)v\big)\\
        &\qquad-l_\triangleleft(\alpha_\triangleright(u)x)v+l_\triangleleft(\beta_\triangleleft(u)x)v-l_\triangleleft(x)\big(u\diamond_\triangleleft v\big)\\
        &\qquad-l_\triangleleft(x)\big(u\diamond_\triangleright v\big)+r_\triangleright(\beta_\triangleleft(v)x)u=0,
    \end{aligned}
\end{equation}
\begin{equation}\tag{U9}\label{U9}
    \begin{aligned}
        &\big(f_\triangleleft(v,u)\triangleleft x\big)-\big(f_\triangleright(u,v)\triangleleft x\big)-\alpha_\triangleleft(v)\alpha_\triangleleft(u)x\\
        &\qquad-\alpha_\triangleleft(v)\alpha_\triangleright(u)x+\alpha_\triangleleft(\big(v\diamond_\triangleleft u\big))x-\alpha_\triangleleft(\big(u\diamond_\triangleright v\big))x\\
        &\qquad+\alpha_\triangleright(u)\alpha_\triangleleft(v)x-f_\triangleleft(v,r_\triangleleft(x)u)-f_\triangleleft(v,r_\triangleright(x)u)\\
        &\qquad+f_\triangleright(u,r_\triangleleft(x)v)=0,
    \end{aligned}
\end{equation}
\begin{equation}\tag{U10}\label{U10}
    \begin{aligned}
        &-\big(v\diamond_\triangleleft r_\triangleleft(x)u\big)-\big(v\diamond_\triangleleft r_\triangleright(x)u\big)+\big(u\diamond_\triangleright r_\triangleleft(x)v\big)\\
        &\qquad-r_\triangleleft(\alpha_\triangleleft(u)x)v-r_\triangleleft(\alpha_\triangleright(u)x)v+r_\triangleleft(x)\big(v\diamond_\triangleleft u\big)\\
        &\qquad-r_\triangleleft(x)\big(u\diamond_\triangleright v\big)+r_\triangleright(\alpha_\triangleleft(v)x)u=0,
    \end{aligned}
\end{equation}
\begin{equation}\tag{U11}\label{U11}
    \begin{aligned}
        &\alpha_\triangleright(u)f_\triangleright(v,w)-\alpha_\triangleright(v)f_\triangleright(u,w)-\beta_\triangleright(w)f_\triangleleft(u,v)\\
        &\qquad+\beta_\triangleright(w)f_\triangleleft(v,u)-\beta_\triangleright(w)f_\triangleright(u,v)+\beta_\triangleright(w)f_\triangleright(v,u)\\
        &\qquad+f_\triangleright(u,\big(v\diamond_\triangleright w\big))-f_\triangleright(v,\big(u\diamond_\triangleright w\big))-f_\triangleright(\big(u\diamond_\triangleleft v\big),w)\\
        &\qquad+f_\triangleright(\big(v\diamond_\triangleleft u\big),w)-f_\triangleright(\big(u\diamond_\triangleright v\big),w)+f_\triangleright(\big(v\diamond_\triangleright u\big),w)=0,
    \end{aligned}
\end{equation}
\begin{equation}\tag{U12}\label{U12}
    \begin{aligned}
        &\big(u\diamond_\triangleright \big(v\diamond_\triangleright w\big)\big)-\big(v\diamond_\triangleright \big(u\diamond_\triangleright w\big)\big)-\big(\big(u\diamond_\triangleleft v\big)\diamond_\triangleright w\big)\\
        &\qquad+\big(\big(v\diamond_\triangleleft u\big)\diamond_\triangleright w\big)-\big(\big(u\diamond_\triangleright v\big)\diamond_\triangleright w\big)+\big(\big(v\diamond_\triangleright u\big)\diamond_\triangleright w\big)\\
        &\qquad-l_\triangleright(f_\triangleleft(u,v))w+l_\triangleright(f_\triangleleft(v,u))w-l_\triangleright(f_\triangleright(u,v))w\\
        &\qquad+l_\triangleright(f_\triangleright(v,u))w-r_\triangleright(f_\triangleright(u,w))v+r_\triangleright(f_\triangleright(v,w))u=0,
    \end{aligned}
\end{equation}
\begin{equation}\tag{U13}\label{U13}
    \begin{aligned}
        &-\alpha_\triangleleft(v)f_\triangleleft(u,w)-\alpha_\triangleleft(v)f_\triangleright(u,w)+\alpha_\triangleright(u)f_\triangleleft(v,w)\\
        &\qquad+\beta_\triangleleft(w)f_\triangleleft(v,u)-\beta_\triangleleft(w)f_\triangleright(u,v)-f_\triangleleft(v,\big(u\diamond_\triangleleft w\big))\\
        &\qquad-f_\triangleleft(v,\big(u\diamond_\triangleright w\big))+f_\triangleleft(\big(v\diamond_\triangleleft u\big),w)-f_\triangleleft(\big(u\diamond_\triangleright v\big),w)\\
        &\qquad+f_\triangleright(u,\big(v\diamond_\triangleleft w\big))=0,
    \end{aligned}
\end{equation}
\begin{equation}\tag{U14}\label{U14}
    \begin{aligned}
        &-\big(v\diamond_\triangleleft \big(u\diamond_\triangleleft w\big)\big)-\big(v\diamond_\triangleleft \big(u\diamond_\triangleright w\big)\big)+\big(\big(v\diamond_\triangleleft u\big)\diamond_\triangleleft w\big)\\
        &\qquad-\big(\big(u\diamond_\triangleright v\big)\diamond_\triangleleft w\big)+\big(u\diamond_\triangleright \big(v\diamond_\triangleleft w\big)\big)+l_\triangleleft(f_\triangleleft(v,u))w\\
        &\qquad-l_\triangleleft(f_\triangleright(u,v))w-r_\triangleleft(f_\triangleleft(u,w))v-r_\triangleleft(f_\triangleright(u,w))v\\
        &\qquad+r_\triangleright(f_\triangleleft(v,w))u=0,
    \end{aligned}
\end{equation}

Table~\ref{tab:unified} records which conditions arise from which type of triple.
Triples with all entries in $A$ yield the defining identities of $A$; triples with two entries in $A$ and one in $V$ yield \eqref{C1}--\eqref{C5} and the module equations \eqref{M1}--\eqref{M5}; triples with one entry in $A$ and two in $V$ yield \eqref{U1}--\eqref{U10}; and triples with all entries in $V$ yield \eqref{U11}--\eqref{U14}.

\begin{table}[ht]
    \centering
    \caption{The pattern analysis for Proposition~\ref{prop:unified}.}\label{tab:unified}
    \begin{tabular}{c|c|c}
        Triple & $A$-component & $V$-component\\\hline
        $(x,0),(y,0),(0,u)$ under \eqref{L1}  & \eqref{C1} & \eqref{M1}\\
        $(x,0),(0,u),(y,0)$ under \eqref{L1}  & \eqref{C2} & $-\eqref{M3}$\\
        $(0,u),(x,0),(y,0)$ under \eqref{L1}  & $-\eqref{C2}$ & \eqref{M3}\\\hline
        $(x,0),(y,0),(0,u)$ under \eqref{L2} & \eqref{C3} & \eqref{M2}\\
        $(x,0),(0,u),(y,0)$ under \eqref{L2} & \eqref{C4} & \eqref{M5}\\
        $(0,u),(x,0),(y,0)$ under \eqref{L2} & \eqref{C5} & \eqref{M4}\\\hline
        $(x,0),(0,u),(0,v)$ under \eqref{L1}  & \eqref{U1} & \eqref{U2}\\
        $(0,u),(x,0),(0,v)$ under \eqref{L1}  & $-\eqref{U1}$ & $-\eqref{U2}$\\
        $(0,u),(0,v),(x,0)$ under \eqref{L1}  & \eqref{U3} & \eqref{U4}\\\hline
        $(x,0),(0,u),(0,v)$ under \eqref{L2} & \eqref{U5} & \eqref{U6}\\
        $(0,u),(x,0),(0,v)$ under \eqref{L2} & \eqref{U7} & \eqref{U8}\\
        $(0,u),(0,v),(x,0)$ under \eqref{L2} & \eqref{U9} & \eqref{U10}\\\hline
        $(0,u),(0,v),(0,w)$ under \eqref{L1}  & \eqref{U11} & \eqref{U12}\\
        $(0,u),(0,v),(0,w)$ under \eqref{L2} & \eqref{U13} & \eqref{U14}\\
    \end{tabular}
\end{table}

\FloatBarrier

\bigskip

\noindent \textbf{Use of Generative-AI tools declaration} AI-assisted tools, including Claude, were used to improve the language and clarity of the
manuscript. The authors reviewed and edited all AI-assisted output and take full responsibility for
the content of the manuscript.

\noindent \textbf{Data Availability Statement} Data sharing does not apply to this article as no new data were created or analyzed in this study.

\medskip

\noindent \textbf{Conflict of Interest} The authors declare that they have no competing financial interests or personal relationships that could have appeared to influence the work reported in this paper.

\medskip

\noindent {\bf Acknowledgements.} The work is supported by the NSF of China (No. 12161013) and the General Program of Guizhou Provincial Basic Research Program (No. MS[2026]072).
%%%%%%%%%%%%%%%%%%%%%%%%%%%%%%%%%%%%%%%%%%%%%%%%%%
%%%%%%%%%%          Reference           %%%%%%%%%%
%%%%%%%%%%%%%%%%%%%%%%%%%%%%%%%%%%%%%%%%%%%%%%%%%%


\begin{thebibliography}{99}

    \bibitem{Agore1}
    A.-L. Agore and G. Militaru, Extending structures for Lie algebras, Monatsh. Math. {\bf 174} (2014), no.~2, 169--193.

    \bibitem{Agore2}
    A.-L. Agore and G. Militaru, Unified products for Leibniz algebras, Linear Algebra Appl. {\bf 439} (2013), no.~9, 2609--2633.

    \bibitem{Agore3}
    A.-L. Agore and G. Militaru, The global extension problem, crossed products and co-flag non-commutative Poisson algebras, J. Algebra {\bf 426} (2015), 1--31.

    \bibitem{AgoreMilitaruCC}
    A.-L. Agore and G. Militaru, Classifying complements for Hopf algebras and Lie algebras, J. Algebra {\bf 391} (2013), 193--208.

    \bibitem{AgoreCC}
    A.-L. Agore, Classifying complements for associative algebras, Linear Algebra Appl. {\bf 446} (2014), 345--355.

    \bibitem{AguiarLoday}
    M. Aguiar and J.-L. Loday, Quadri-algebras, J. Pure Appl. Algebra {\bf 191} (2004), no.~3, 205--221.

    \bibitem{Bai2}
    C. Bai, Left-symmetric bialgebras and an analogue of the classical Yang--Baxter equation, Commun. Contemp. Math. {\bf 10} (2008), no.~2, 221--260.

    \bibitem{BGLM}
    C. Bai, L. Guo, G. Liu and T. Ma, Rota--Baxter Lie bialgebras, classical Yang--Baxter equations and special L-dendriform bialgebras, Algebr. Represent. Theory {\bf 27} (2024), no.~2, 1347--1372.

    \bibitem{BLN}
    C. Bai, L. Liu and X. Ni, Some results on L-dendriform algebras, J. Geom. Phys. {\bf 60} (2010), no.~6-8, 940--950.

    \bibitem{Burde}
    D. Burde, Left-symmetric algebras, or pre-Lie algebras in geometry and physics, Cent. Eur. J. Math. {\bf 4} (2006), no.~3, 323--357.

    \bibitem{3Ldend}
    T. Chtioui and S. Mabrouk, 3-L-dendriform algebras and generalized derivations, Filomat {\bf 35} (2021), no.~6, 1949--1961.

    \bibitem{GaoLiuBai}
    D. Gao, G. Liu and C. Bai, Anti-dendriform algebras, new splitting of operations and Novikov-type algebras, J. Algebraic Combin. {\bf 59} (2024), no.~3, 661--696.

    \bibitem{LHB}
    X. Li, D. Hou and C. Bai, Rota--Baxter operators on pre-Lie algebras, J. Nonlinear Math. Phys. {\bf 14} (2007), no.~2, 269--289.

    \bibitem{LiuBai}
    G. Liu and C. Bai, Anti-pre-Lie algebras, Novikov algebras and commutative $2$-cocycles on Lie algebras, J. Algebra {\bf 609} (2022), 337--379.

    \bibitem{Loday1}
    J.-L. Loday, Dialgebras, in {\it Dialgebras and related operads}, 7--66, Lecture Notes in Math., 1763, Springer, Berlin, 2001.

    \bibitem{Loday2}
    J.-L. Loday, Scindement d'associativit\'e{} et alg\`ebres de Hopf, in {\it Actes des Journ\'ees Math\'ematiques \`a{} la M\'emoire de Jean Leray}, 155--172, S\'emin. Congr., 9, Soc. Math. France, Paris, 2004.

    \bibitem{NiBai}
    X. Ni and C. Bai, Pseudo-Hessian Lie algebras and L-dendriform bialgebras, J. Algebra {\bf 400} (2014), 273--289.

    \bibitem{Ronco}
    M.~O. Ronco, Primitive elements in a free dendriform algebra, in {\it New trends in Hopf algebra theory (La Falda, 1999)}, 245--263, Contemp. Math., 267, Amer. Math. Soc., Providence, RI, 2000.

    \bibitem{LeibnizDend}
    Q. Sun and S. Guo, Leibniz-dendriform bialgebras and relative Rota--Baxter operators, J. Algebra {\bf 713} (2027), 797--844.

    \bibitem{SunZeng}
    Q. Sun and X. Zeng, Extending structures for anti-dendriform algebras and anti-dendriform bialgebras, J. Algebra {\bf 682} (2025), 723--770.

    \bibitem{Uchino}
    K. Uchino, Quantum analogy of Poisson geometry, related dendriform algebras and Rota--Baxter operators, Lett. Math. Phys. {\bf 85} (2008), no.~2-3, 91--109.

    \bibitem{Vallette}
    B. Vallette, Manin products, Koszul duality, Loday algebras and Deligne conjecture, J. Reine Angew. Math. {\bf 620} (2008), 105--164.

    \bibitem{Zinbiel}
      T. Zhang, Extending structures for 3-Lie algebras, Commun. Algebra {\bf 50} (2022), 1469--1497.

    \bibitem{ZhangWang}
    Y. Zhang and J. Wang, Extending structures for dendriform algebras, J. Algebra {\bf 664} (2025), 671--718.

    \bibitem{prePoisson}
    Q.~W. Zhu, G. Liu and Q. Sun, Extending structures for pre-Poisson algebras and pre-Poisson bialgebras, Commun. Algebra {\bf 54} (2026), no.~4, 1418--1447.

\end{thebibliography}
\end{document}